\documentclass[options]{amsart}
\usepackage{latexsym,ifthen}
\usepackage{amsmath,amssymb,array,booktabs,tabularx}
\usepackage[toc,page,title,titletoc,header]{appendix}
\usepackage{enumerate}
\usepackage{graphicx}
\usepackage{bm}
\usepackage{subfigure}
\usepackage{float}

\usepackage{tikz-cd}
\usepackage{caption}

\usepackage{multirow}
\usepackage{mathrsfs}

\usepackage{hyperref}
\usepackage{float}

\usepackage{cleveref}
\usepackage{graphicx}

\newtheorem{theorem}{Theorem}[section]
\newtheorem{lemma}[theorem]{Lemma}

\newtheorem{claim}[theorem]{Claim}
\newtheorem{corollary}[theorem]{Corollary}

\theoremstyle{definition}
\newtheorem{definition}[theorem]{Definition}

\theoremstyle{remark}
\newtheorem{remark}[theorem]{Remark}
\newtheorem {question}[theorem]{Question}
\numberwithin{equation}{section}

\theoremstyle{noparens}
\newtheorem*{question*}{Question}
\newtheorem*{theorem*}{Theorem}

\crefname{claim}{claim}{claims}
\Crefname{claim}{Claim}{Claims}

\def\msf{\mathsf}

\def\mcal{\mathcal}
\def\h{\hat}
\def\t{\tilde}

\def\uhr{\upharpoonright}

\def\uhr{\upharpoonright}
\def\h{\hat}

  \def\cT{S}
  
  \def\Psid{\Psi^{-1} }
  
  \def\strongcomp{strongly c.e.}
  
  \def\Ld{\mathcal L}
  \def\Ln{\mcal L}
  \def\encode{encode}
  \def\ehd{eHD}
  \def\nonmin{NonMinTD}
 
 \title{Coding Power of Diagonally non Computable Functions}

 \author{Lu Liu}
\address{School of Mathematics and Statistics,
Central South University,
City Changsha, Hunan Province,
China. 410083}
\thanks{The author is supported by the National Natural Science Foundation of China (Grant No. 12471002).}
\email{g.jiayi.liu@gmail.com}

\begin{document}

\begin{abstract}
For a function $x\in\omega^\omega$,
a function $y$ is a Diagonally non computable
(hence $\msf{DNR}$)
solution to $x$ iff $y(n)\ne x(n)$.
For function $h\in\omega^\omega$,
$y$ is a $\msf{DNR}_h$ solution to $x$
if in addition it is dominated by $h$.
We study the coding power of
 $\msf{DNR}_h$ (for computable
non decreasing function $h$)
in terms of computability:
for a set $\mcal W\subseteq\omega^\omega$,
we say $\msf{DNR}_h$ \emph{\encode}
$\mcal W $ iff
 there exists a $x\in\omega^\omega$
 such that all $\msf{DNR}_h$ solution to $x$
 computes some member of $\mcal W$.
We study the \encode\ power of $\msf{DNR}_h$
for the following classes:
\ehd$_\alpha$——the set of 
reals (in $2^\omega$) of effective hausdorrf dimension $\alpha$;
 \nonmin——the set of reals of non minimal Turing degree.
We show 
that for computable non decreasing function $h\in\omega^\omega$,
\begin{enumerate}
\item There is a real of effective hausdorrf 
dimension one that is of minimal Turing degree.
\item $ \msf{DNR}_{\Omega(n)}$ does not \encode\ \nonmin.
In particular, for every $\epsilon >0$,
there is a $\msf{DNR}$ function bounded by $n\mapsto \epsilon n$
that is of minimal Turing degree.
\item 
$ \msf{DNR}_h$ \encode\  \ehd$_1$ if and only if $ \log h(n)/\log n\rightarrow 0$.

\item For any  $\epsilon>0$, $\msf{DNR}_{n^{1-\epsilon}}$
\encode\ \ehd$_{\geq \epsilon}$ while $\msf{DNR}_{n^{1+\epsilon}} $ does not
\encode\ \ehd$_{>0}$.

\end{enumerate}

 The above (relativzed)
result (1), combined with other known results,
shows  that  the classical Hausdorff dimension of the following sets is 1:  minimal Turing degree,
every maximal antichain of nonzero Turing degree.
\end{abstract}
\maketitle

\section{Introduction}
\label{dnrencode-secintro}

Recall 
that a function $x\in \omega^\omega$ is Diagonally non computable (hence $\msf{DNR}$)
iff for every $n\in\omega$, 
$x(n)\ne \Psi_n(n)$ provided $\Psi_n(n)$ converges.
The $\msf{DNR}$ function's computability power
is well studied.
Every $\msf{DNR}$ function bounded by a constant is of PA-degree;
and conversely every PA-degree computes such a function (Carl Jockusch~\cite[Theorem~5]{Jockusch1989}).
\begin{align}\nonumber
&\text{What can be computed by a $\msf{DNR}$ function}\\ \nonumber
&\text{when we 
allow different bound.
}
\end{align}
\noindent If one considers relativization, then it is natural to 
think of $\msf{DNR}$ as a problem:
For a function $x\in\omega^\omega$,
a function $y\in\omega^\omega$ is a   $\msf{DNR}$-\emph{solution}
 to $x$ iff $y(n)\ne x(n)$ for all $n\in\omega$.
For function $h\in\omega^\omega$,
$y$ is a $\msf{DNR}_h$ solution to $x$
if in addition it is dominated by $h$.
We refer to $x\in\omega^\omega$ as a $\msf{DNR}$-\emph{instance}.

For a class $\mcal W\subseteq\omega^\omega$ of oracles,
we say $\msf{DNR}_h$ \emph{\encode\ }$\mcal W$
iff there is a $\msf{DNR}_h$-instance
$x\in\omega^\omega$ such that for \emph{every} $\msf{DNR}_h$-solution
$y$ to $x$, we have $y$ computes \emph{some} member of $\mcal W$.
While $\msf{DNR}_h$ \encode\ $\mcal W$
is seen as that some $\msf{DNR}$-instance $x$ contains the information of $\mcal W$.
Obviously, the larger $h$ is,
the more solution $\msf{DNR}_h$ have,
therefore the weaker the coding power of $\msf{DNR}_h$ is.
For example, by the results of Carl Jockusch~\cite[Theorem~5]{Jockusch1989},
for   computable non decreasing function $h$,
$\msf{DNR}_h$ \encode\ PA-degree if and only if $h$ is bounded. 
Given a class of oracles $\mcal W$,
\begin{align}\nonumber
&\text{At which point of function }h, \text{ does }\msf{DNR}_h\\ \nonumber
&\text{ changes from \encode\ $\mcal W$ to non \encode\ }\mcal W.
\end{align}
Unlike the case for PA-degree, for most of classes, the answer remains unknown.

\ \\

\noindent\textbf{Other motivations.}
Another motivation to study the \encode\ power of $\msf{DNR}_h$
is the following question (see Rod Downey and Denis Hirschfeldt~\cite[p.~1]{DowneyHirschfeldtErrata} ):
\begin{align}\label{mhs-eqques0}
&\text{Is there a real with minimal Turing degree and}\\ \nonumber
&\text{ has effective hausdorrf dimension 1}.
\end{align}
It is known that for some computable non decreasing unbounded function $h$,
$\msf{DNR}_h$ \encode\ the set of reals with effective hausdorrf dimension 1~\cite[Theorem~4.9]{GreenbergMiller2011}.
Therefore, to address Question (\ref{mhs-eqques0}),
it suffices to show that for every computable non decreasing unbounded function $h$,
every 
$\msf{DNR}_h$-instance $x\in\omega^\omega$, there is a $\msf{DNR}_h$-solution $y$
to $x$ that is of minimal Turing degree. i.e.,
$\msf{DNR}_h$ does not \encode\ the set of non minimal Turing degree.
This is yet unknown.
That said, we show that there is a minimal Turing degree with effective hausdorrf dimension 1
addressing question (\ref{mhs-eqques0}) in affirmative (see \Cref{mhs-coromindegehd1}).

Joe Miller~\cite{Miller2012Questions}
asked for the classical Hausdorff dimension of the set   of
binary reals of minimal Turing degree. 
Sirun Song and
Liang Yu~\cite[Introduction]{SongYu2026} asked about the classical Hausdorrf dimension of 
a maximal antichain of nonzero Turing degrees.
They point out that the classical
Hausdorff dimension of the set of (binary) reals of minimal Turing degree is a
lower bound for the classical Hausdorff dimension of every maximal antichain of
Turing degrees. They left the exact
value of this dimension open. Earlier results 
shows that a maximal antichain of nonzero Turing degree can be small
in terms of Lebesgue measure.
Liang Yu~\cite{Yu2006} showed that it can be Lebesgue
nonmeasurable. Under the assumption that every real is constructible,
C.~T. Chong and Liang Yu~\cite[Corollary~3.4]{ChongYu2007} constructed
a maximal antichain of nonzero Turing degrees that is Lebesgue
null. They later proved in ZFC that there are Lebesgue null maximal
antichains of Turing degrees and of hyperdegrees~\cite{ChongYu2016}.
Sirun Song and Liang Yu~\cite[Theorem~2.15]{SongYu2026} showed that
the antichains from the latter construction have Hausdorff dimension one.
Andrew Marks, Dino Rossegger, and Theodore Slaman%
~\cite[Corollary~3.6]{MarksRosseggerSlaman2026} proved that every locally
countable Borel quasi-order on Cantor space has a closed antichain of
Hausdorff dimension one. Applying their result to Turing reducibility
and extending the resulting antichain of degrees to a maximal one
gives a maximal antichain of nonzero Turing degrees of Hausdorff
dimension one. 

On the other hand, the classical
Hausdorrf dimension of a set can be characterized by the effective hausdorrf dimension 
of elements of that set
 according to  the Point-to-Set principle by
Jack Lutz and Neil Lutz \cite{LutzLutz2018}.
Thus, our result on effective hausdorrf dimension
 for minimal degree
combined with the other results (including Point-to-Set principle),
shows  that  the classical Hausdorff dimension of:  minimal Turing degree,
every maximal antichain,
  is 1 (see \Cref{mhs-coro3}\Cref{mhs-coro2}).

We study the coding power of $\msf{DNR}_h$
with respect to the   classes: given by non minimal Turing degrees
and effective hausdorrf dimension;
and addresses Question \ref{mhs-eqques0} in affirmative.
\begin{itemize}

\item A nonzero Turing degree $\mathbf d$ is \emph{minimal} iff there is no Turing degree 
strictly between
$\mathbf 0$ and $\mathbf d$.
We let \nonmin\ denote the set of reals with non minimal
and non zero Turing degree.

\item 
Let $K$ denote the Kolmogorov complexity function
(for basic knowledge of Computable Randomness Theory, see e.g. Rod Downey and Denis Hirschfeldt~\cite{DowneyHirschfeldt2010} and Andr\'e Nies~\cite{Nies2009}).
 For a real $x\in 2^\omega$,
the effective hausdorrf dimension
of $x$ refers to 
$$
\liminf_n \frac{K(x\uhr n)}{n}.
$$
Let \ehd$_\alpha$ denote the set of reals with effective housdorrf dimension $\alpha$;
similarly for \ehd$_{>0}$ etc.

\end{itemize}

\noindent\textbf{Closely related literature review.}
For the class \nonmin:
Masahiro Kumabe and Andrew Lewis
\cite{KumabeLewis2009} proved that 
there exists a $\msf{DNR}$ function
of  minimal degree exists. i.e.,
Their proof can be easily adapted to prove
(unbounded) $\msf{DNR}$ does not \encode\ \nonmin.
For each oracle, Mushfeq Khan's construction, published with Joseph Miller~\cite[Theorem~5.1 and \S~5.6]{KhanMiller2017}, gives a
computable non decreasing function
$h$ such that $\msf{DNR}_h$ does not \encode\ \nonmin.
A sufficient growth condition for their construction is
\[
\lim_{n\to\infty}\frac{h(n)}{2^{k\prod_{m<n}h(m)}}=\infty
\qquad\text{for every }k>0.
\]
Lu Liu \cite[Theorem~3.1]{Liu2019} 
improved this bound to: $h(n)/(\prod_{m<n}h(m))^k\to\infty$ for every $k>0$.
Rod Downey and Noam Greenberg \cite{DowneyGreenberg2008} constructed a minimal-degree real of effective packing dimension one.
Sirun Song and Liang Yu~\cite[\S~5]{SongYu2026} showed that the classical
Hausdorff dimension of the set of reals of minimal Turing degree is a
lower bound for the Hausdorff dimension of every maximal antichain of
Turing degrees, viewed as the union of its degrees. They left the exact
value of this dimension open. In the effective setting,
\Cref{mhs-coromindegehd1} establishes the existence of a real of minimal
Turing degree and effective Hausdorff dimension one.

For the class \ehd:
Noam Greenberg and Joseph Miller~\cite[Theorem~4.9]{GreenbergMiller2011} found a computable non decreasing
unbounded function $h$ such that every     $\msf{DNR}_h$ function computes a real of effective Hausdorff dimension one.
i.e., $\msf{DNR}_h$ \encode\ \ehd$_1$.
Hayden Jananthan \cite[Example~IV.4.9]{Jananthan2021} 
improved this result by showing $\msf{DNR}_{(\log_2 n)^\beta}$ \encode\ \ehd$_1$
when $0<\beta<1/2$.

For classes related to \ehd$_1$:
for each computable 
non decreasing unbounded function $h$, Khan and Miller~\cite[Theorem~4.2]{KhanMiller2017} constructed a    $\msf{DNR}_h$ function computing no Kurtz random real.
Lu Liu \cite[Corollary~5.4]{Liu2015} constructed a   $\msf{DNR}$ function computing no real of positive effective Hausdorff dimension.

\noindent
\textbf{Literature of $\msf{DNR}$
in reverse mathematics.}

In reverse mathematics, $\mathsf{DNR}$
regarded as a principle  asserting that for every oracle $x$ there is a function diagonally nonrecursive relative to $x$.
Over $\mathsf{RCA}_0$, the principle $\msf{DNR}_2$ asserting that every oracle
admits a binary-valued diagonally nonrecursive function relative to it is
equivalent to $\mathsf{WKL}_0$. This equivalence goes back to Carl Jockusch
and Robert Soare~\cite{JockuschSoare1972}.
See Fran{\c{c}}ois Dorais, Jeffry Hirst, and Paul Shafer~\cite[\S~2.4]{DoraisHirstShafer2015}
for its reverse-mathematical formulation.
Klaus Ambos-Spies, Bj{\o}rn Kjos-Hanssen, Steffen Lempp, and Theodore Slaman
\cite{AmbosSpiesEtAl2004}
(and later Lu Liu \cite{Liu2015}) showed that  $\mathsf{DNR}$ is strictly weaker than $\mathsf{WWKL}_0$.
Fran{\c{c}}ois Dorais, Jeffry Hirst, and Paul Shafer
\cite{DoraisHirstShafer2015} proved that the existence of a single finite bound for all oracles does not imply $\mathsf{WKL}_0$ over $\mathsf{RCA}_0+\mathsf{B}\Sigma^0_2$
(this is analog for saying $\msf{DNR}_h $ not \encode\ $\msf{DNR}_2$
for unbounded computable non decreasing function $h$).
For each computable non decreasing unbounded function $h$, Ludovic Patey
\cite[Theorem~4.1]{Patey2015} constructed an $\omega$-model of $\msf{DNR}_h$ in which the two-color Ramsey-type graph coloring principle $\mathsf{RCOLOR}_2$ fails.

\subsection{Summarize of main results.}
Let $h\in\omega^\omega$ be a computable 
non decreasing function.
We prove the following.
\begin{enumerate}

\item There exists a real of minimal Turing degree
that has effective hausdorrf dimension 1 (Section \ref{mhs-secminibushy} \Cref{mhs-coromindegehd1}).

\item $ \msf{DNR}_{\Omega(n)}$ does not \encode\ \nonmin\ (Section \ref{mhs-secminibushy22} \Cref{mhs-th022}).

\item For any $0\leq \varepsilon <1$, if $ \log h(n)/\log n\rightarrow \varepsilon$,
then $ \msf{DNR}_h$ \encode\  \ehd$_{\geq 1-\varepsilon}$
(Section \ref{dnrencode-secencode}  \Cref{dnrencode-prop0}).

\item If $\limsup_n \log h(n)/\log n>0$,
then $ \msf{DNR}_h$  does not \encode\  \ehd$_1$
(Section \ref{dnrencode-secnonencodeone} \Cref{dnrencode-prop1}).

\item For any  $\epsilon>0$,  $\msf{DNR}_{n^{1+\epsilon}} $ does not
\encode\ \ehd$_{>0}$ (Section \ref{dnrencode-sectionnonencodepositive} \Cref{enrencode-propnonencodepositiveehd}).

\end{enumerate}

The following   \Cref{tab:dnr-encoding-bounds}
summarizes the above results for coding power of $\msf{DNR}_h$
and presents some open questions.

\begin{table}[H]
 
\centering
\small
\setlength{\tabcolsep}{4pt}
\renewcommand{\arraystretch}{1.16}
\begin{tabularx}{\linewidth}{@{}
  >{\raggedright\arraybackslash}p{.20\linewidth}
  >{\raggedright\arraybackslash}X
  >{\raggedright\arraybackslash}p{.153\linewidth}
  @{\hspace{11pt}}
  >{\raggedright\arraybackslash}X
  >{\raggedright\arraybackslash}p{.153\linewidth}@{}}
\toprule
Class \(\mcal W\) &
\textbf{Known functions}\newline s.t. \(\mathrm{DNR}_h\) encodes \(\mcal W\) &
\textbf{Next unknown}\newline \textbf{ } &
\textbf{Known functions}\newline s.t. \(\mathrm{DNR}_h\) does not encode \(\mcal W\) &
\textbf{Next unknown}\newline \textbf{ } \\
\midrule
PA degrees &
\( O(1)\) &
None &
\( \omega(1)\) &
None \\
\addlinespace[5pt]
\nonmin &
\( O(1)\) &
$\omega(1)$ &
Linear &
$n^{1-\epsilon}$ \\
\addlinespace[5pt]
\ehd$_1$ &
\(\frac{ \log h(n)}{\log(n)}\rightarrow 0\) &
  None  &
$  \neg \big[\frac{ \log h(n)}{\log(n)}\rightarrow 0\big]$ &
None \\
\addlinespace[5pt]
\ehd$_{>0}$ &
$ n^{1-\epsilon}$ &
Linear &
\( n^{1+\epsilon}\) &
Linear \\
\bottomrule
\end{tabularx}
\caption{ }
\label{tab:dnr-encoding-bounds}

\smallskip
\begin{minipage}{\linewidth}
\footnotesize
 
\end{minipage}
\end{table}

\noindent\textbf{Corollaries and questions.}

For a real $x\in\mathbb R$,
its Turing degree refers to the 
Turing degree of its representation,
say its binary expansion
\footnote{There are other representation of reals,
say a sequence of rational number $x_n$ so that 
$|x_n-x|<2^{-n}$.
These representations are equivalent in the sense 
that for every two types of representation,
every member of one type computes some member of the other type.
Therefore, the binary expansion of $x$ has the smallest Turing degree 
among all representations (whatever type) of $x$. }.
\begin{corollary}\label{mhs-coro3}
The classical Hausdorrf dimension of the
set of reals in $\mathbb R$ with minimal Turing degree
is $1$.
\end{corollary}
\begin{proof}
For an oracle $D$, a real $z\in 2^\omega$,
let $\dim_{\mathrm{eH}}^D(z)$ denote the 
effective hausdorrf dimension of $z$ relative to $D$:
$$\dim_{\mathrm{eH}}^D(z):= \liminf_n \frac{K^D(z\uhr n)}{n}.$$
Where $K^D$ is Kolmogorov complexity function relative to $D$.
For a real $x\in\mathbb R$,
$\dim^D_{\mathrm{eH}}(x)$ refers 
to $$
\dim^D_{\mathrm{eH}}(\text{the binary expansion of }x).
$$
\noindent
Recall the
 Point-to-Set principle of Jack Lutz and Neil Lutz~\cite{LutzLutz2018}:
for any set $\mcal X\subseteq \mathbb R$,
\[
\dim_{\mathrm H}(\mcal X)
=\min_{D\in 2^\omega}\sup_{x\in\mcal X}\dim_{\mathrm{eH}}^D(x).
\]
Thus, taking $\mcal X$ to be the set of $x\in \mathbb R$
with minimal Turing degree,
the conclusion follows from \Cref{mhs-coromindegehd1}.

\end{proof}

\begin{corollary}\label{mhs-coro2}
The classical Hausdorff dimension of every maximal antichain of nonzero 
Turing degrees is 1.
\end{corollary}
\begin{proof}
Let $\mcal X\subseteq 2^\omega$ be 
(the union of) a maximal antichain in the nonzero Turing degrees.
Fix an oracle $D\in 2^\omega$ and use \Cref{mhs-coromindegehd1} to choose
a $z\in 2^\omega$ of minimal Turing degree with $\dim_{\mathrm{eH}}^D(z)=1$.

Following Sirun Song and Liang Yu~\cite[\S~5]{SongYu2026}'s argument,
by maximality, some $y\in 2^\omega$ of degree in $\mcal X$ is Turing comparable
with $z$. Since $z$ has minimal Turing degree and $y$ has nonzero Turing degree,
we have $z\leq_T y$.
Form a $x\in 2^\omega$ by placing the bits of $y$ at positions $2^k$, for
$k\in\omega$, and the bits of $z$ in order at the remaining positions.
Then $x\equiv_T y$. Deleting the positions $2^k$ from $x\upharpoonright n$
computably recovers a prefix of $z$ of length $n-O(\log n)$.
This gives
$$\dim_{\mathrm{eH}}^D(x)\geq\dim_{\mathrm{eH}}^D(z)=1.$$

Thus for every oracle $D$ the antichain contains a degree with a representative
of effective Hausdorff dimension 1 relative to $D$.
The Point-to-Set principle now gives the result.

\end{proof}

\begin{question}
Let rational $\epsilon>0$.
Does $\msf{DNR}_{\epsilon n}$ \encode\ \ehd$_{>0}$.
\end{question}

\begin{question}[{cf.\ Joseph Miller~\cite{Miller2012Questions}}]
Is there a computable non decreasing unbounded function $h\in\omega^\omega$
such that $\msf{DNR}_h$ \encode\ \nonmin.

\end{question}

\noindent\textbf{Organization.}
The organization is clear 
as each section or subsection
is devoted to proving one of the main results.
We end this section by
giving necessary notations.

\subsection{Notation}

\ \\

\noindent\textbf{String.}
For strings $\sigma,\rho\in 2^{<\omega}\cup 2^\omega$, 
we write $\sigma\succeq\rho$ if $\sigma$ extends $\rho$;
let $[\sigma]^\preceq $ be the set of strings extending $\sigma$;
let $[\sigma,\rho]$ denote the set of $\sigma\preceq\tau\preceq\rho$;
let $$[\sigma] := \{x\in \omega^\omega:x\succeq\sigma\}.$$
 We write $\sigma\uhr n$ for the string $\sigma(0)\cdots\sigma(n-1)$ 
 (if $n>|\sigma|$, then $\sigma\uhr n:= \sigma$);
write $|\sigma|$ for the length of $\sigma$.
We  write $\sigma\rho$
or $\sigma\cdot\rho$  for the concatenation of $\sigma$ and $\rho$.
For a set $A\subseteq 2^{<\omega}$, let $[A]^\preceq := \cup_{\sigma\in A}[\sigma]^\preceq$;
and  $[A]: = \cup_{\sigma\in A}[\sigma]$.

For a set $I\subseteq \omega$,
a  partial function $\sigma:I\rightarrow\omega$
is also referred as \emph{partial string}
and let $\omega^I$ denote the set of partial strings with domain $I$.
The above string notation (such as $[\sigma], [\sigma]^\preceq$ etc) generalize naturally
to partial strings.
For a function $h\in\omega^\omega$,
we write $h^I$ to denote the 
 set of partial strings $\sigma\in \omega^I$
so that $h$ dominates $\sigma$ 
(or equivalently $\sigma(n)\in h(n)$ for all $n\in I$).

\noindent\textbf{Tree.}
A tree $T\subseteq \omega^{<\omega}$
is such a set that for some   prefix free set $B\subseteq T$,
$T\subseteq [B]^\preceq$ and  is downward closed over $B$
i.e., For every $\sigma\in T$, every $\eta\in B$ with $\eta\preceq\sigma$,
$[\eta,\sigma]\subseteq T$.
Members of $B$ are called \emph{roots} of $T$.
A node $\sigma\in T$ is a \emph{leaf} of $T$ iff $\sigma$ admits no successor in $T$;
let $\ell(T)$ denote the set of leaves of $T$.
We say $T$ is \emph{pruned} iff $T$ has no leaf (so every nonempty pruned tree must 
be infinite).
Let $[T]$ denote the set of infinite paths through $T$.
i.e., $x\in\omega^\omega$ so that $x\succ \eta$
and $x\uhr n\in T$ for all $n\geq|\eta|$ where
$\eta$ is a  root of $T$.

\noindent\textbf{Measure.}
For a set $Q\subseteq 2^\omega$, let $\mu(Q)$ denote 
the Lebesgue measure of $Q$.
For a set $A\subseteq 2^{\subseteq\omega}$, we write $\mu(A)$ for
$\mu([A])$. Similarly for other measures.

\noindent\textbf{Others.}
We often treat a natural number $n$ as the set $\{0,\cdots, n-1\}$.


\section{Forcing a minimal degree on a bushy tree}
\label{mhs-secminibushy}

In this section, we show (\Cref{mhs-th0})  
for every effective tree that is bushy enough,
cutting out a small amount of nodes from that tree,
one can still forces a minimal degree through that tree.
For $h\in\omega^\omega$,
let 
\begin{align}\label{mhs-eqdefN}
N_h(n):= 2+\log_2 |h^{<\omega}\cap \omega^n| = 2+\sum_{m< n} \log_2(h(m)).
\end{align}
\begin{theorem}
\label{mhs-th0}
Let computable non decreasing unbounded function $h\in\omega^\omega$
(with $h>1$)
and
computable function  $ q^*:\omega\rightarrow\mathbb R^{>0}$ 
such that  $$\frac{h(n)}{q^*(n)N_h(n)^k}\rightarrow\infty
\text{ for all }k\in\omega.$$
Let  pruned tree $T^*\subseteq h^{<\omega}$
 rooted at empty string   so that 
$h^{<\omega}\setminus T^*$ is $q^*$-small over each node $\sigma\in T^*$.
Then there exists a $G\in [T^*]$ such that $G$
has minimal Turing degree.
\end{theorem}

We will prove \Cref{mhs-th0} 
in Section \ref{mhs-secth0} and \ref{mhs-seclemext}.
And then we use \Cref{mhs-th0}
to show (in Section \ref{mhs-secmineff} \Cref{mhs-coromindegehd1}) that there is real of effective hausdorrf dimension 1
that has minimal Turing degree.

\subsection{Proof of \Cref{mhs-th0}}
\label{mhs-secth0}
\ \\
\noindent\textbf{Terminology.}
In this paper, for a tree $T\subseteq \omega^{<\omega}$,
we say:
\begin{itemize}
\item Tree $T$ is 
\emph{\strongcomp} iff roughly speaking,
$T$ is c.e. but every node of $T $ only has one chance to determine (all of)
its immediate successors. More precisely, there is a computable 
sequence $(T_s: s\in\omega)$ of finite trees with $T = \cup_s T_s$
\footnote{It means the function $s\mapsto $ canonical index of set $T_s$
is computable.} such that 
$T_s\subseteq T_{s+1}$ and $T_{s+1}\setminus T_s\subseteq [\ell(T_s)]^\preceq$.

\item For a function $p:\omega\rightarrow\mathbb R^{>0}$,
tree $T$
is \emph{$p$-bushy} iff for every non leaf $\sigma$ of $T$,
$\sigma $ admit at least $p(|\sigma|)$ many immediate successors in $T$;
\item A set $B\subseteq \omega^{<\omega}$
is $p$-\emph{big over $\sigma$} iff 
there is a finite $p$-bushy tree $S$ rooted at $\sigma$
such that $\ell(S)\subseteq B$. We say $B$ is \emph{$p$-small over $\sigma$}
iff it is not $p$-big over $\sigma$.

\end{itemize}

\noindent\textbf{Framework.}
We will build a sequence of forcing conditions
each 
 satisfies some requirement concerning minimal Turing degree
 so that in the end all requirements are satisfied.
\begin{definition}[condition]
\label{mhs-defconditionth0}
A \emph{condition} $d$ in Section \ref{mhs-secminibushy}
is a tuple $(  \cT, T)$
where for some string $\eta\in\omega^{<\omega}$, $\cT, T$ are
infinite trees rooted at $\eta$
such that 
\begin{enumerate}
\item $\cT\subseteq h^{<\omega}$ is \strongcomp;
and $T\subseteq \cT$ is pruned;
\item For some computable function $p,q:\omega\rightarrow\mathbb R^{>0}$
with 
\begin{align}\label{mhs-eqhyppq0}
 \dfrac{p(n)}{q(n)N_h(n)^k}\rightarrow \infty\text{ for all }k\in\omega,
\end{align}
we have $\cT $ is $p$-bushy; and $\cT\setminus T$
is $q$-small over each $\sigma\in T$.
\end{enumerate}
\end{definition}

\noindent We emphasize that there is \emph{no} complexity restriction on $T$.
Intuitively, 
\begin{align}\nonumber
&\text{a condition $(\cT,T)$ is seen as 
a set of}\\ \nonumber
&\text{candidates of the desired $G$, namely $[T]$.
}
\end{align}
An example
of condition is $(h^{<\omega}, T^*)$
witnessed by  root $\bot$
(the empty string),  computable function $h$ and  $q^*$.
Also note that $T$ must be $(p-q)$-bushy.

For each Turing functional $\Psi$,
we will satisfy
requirement $\mcal R_\Psi$:
\begin{align}\nonumber
&\Psi^G\text{ is non total or }
 \text{   computable }\\ \nonumber
&\text{or }\Psi^G\geq_T G.
\end{align}
A condition $(\cT,T)$ \emph{satisfies}
(also called \emph{forces}) a requirement
iff every member $X\in [T]$
satisfies it (similarly for satisfying a clause
of a requirement).
Obviously, it suffices to show that
a given condition can be extended to 
satisfy a given requirement.
\begin{lemma}[Extension]
\label{mhs-lemextkey}
Let condition $( \cT, T)$
witnessed by $\eta ,p ,q $; let
Turing function $\Psi$.
There is an 
extension of $(\cT, T)$
that satisfies $\mcal R_\Psi$.

\end{lemma}
It is obvious how to prove Theorem \ref{mhs-th0} using
Lemma \ref{mhs-lemextkey}. We may assume $[T^*]$ admits no
computable member otherwise prune $T^*$ slightly to achieve this.
Using Lemma \ref{mhs-lemextkey} repeatedly,  we obtain
a sequence of conditions $(S_t,T_t)_{t\in\omega}$
(with $S_0 = h^{<\omega}, T_0 = T^*$) each extending the previous one
such that every requirement is satisfied by one of the conditions.
Therefore (every) $G\in \cap_t [T_t]$
is as desired.

The rest of Section \ref{mhs-secminibushy}
will prove Lemma \ref{mhs-lemextkey}.
Before that, we firstly review the bushy tree combinatorics.

\noindent\textbf{Review of   bushy tree combinatorics.}

Given a set $B\subseteq \omega^{<\omega}$,
the set of bigness index of $B$
(the set of function $q$ so that $B$ is $q$-big)
can be seen as a ``measure" of how large $B$ 
is. Actually, this ``measure" does behave like a additive measure:
 \begin{enumerate}
 \item Small unions small is small; therefore
 
 \item Big minus small is big.
 \item Big concatenated  with big is big.
 \item Pruning due to a small set 
 yields a tree with small complement.
 \end{enumerate}
 More precisely, let $p,q\in\omega^\omega$,
 let tree $\cT, T$ rooted at $\eta$, set $A,B\subseteq \omega^{<\omega}$:

  \begin{lemma}[Measure behaviour]
 \label{mhs-lembushymeasure}
  Let $B,A\subseteq \omega^{<\omega}$.
  \begin{enumerate}
  \item 
  If $B $ is $p$-big over $\eta$ and $A$ is $q$-small over $\eta$, then
  $B\setminus A$ is $(p-q)$-big over $\eta$.
 \item 
 If  $A_i$ is $q_i$-small over $\eta$ (for each $i<2$), then $A_0\cup A_1$ is $(q_0+q_1)$-small over $\eta$.
 \end{enumerate}
   \end{lemma}
   \begin{proof}
   Well known and omitted (see Mushfeq Khan and Joseph Miller~\cite[Lemma~2.7 and \S~5]{KhanMiller2017}).
   \end{proof}
      
      \begin{lemma}[Concatenation]
  \label{mhs-lembushyconcatenation}
Suppose $B$ is $p$-big over $\eta$
  and for each $\sigma\in B$, let
  set $B_\sigma$ be $p$-big over $\sigma$ for all $\sigma\in B$.
  Then $\cup_{\sigma\in B}B_\sigma$ is $p$-big over $\eta$.
 \end{lemma}
    \begin{proof}
   Well known and omitted (see Mushfeq Khan and Joseph Miller~\cite[Lemma~2.6]{KhanMiller2017}).
   \end{proof}
It will be convenient to have the following.
\begin{lemma}
[Pruning]
\label{mhs-lembushyprune}
We have
\begin{enumerate}
\item Set $[B]^\preceq$ is $p$-big over $\eta$ if and only if 
$B$ is.
 
\item Suppose $A$ is $q$-small over $\eta$
and $T $ is $p$-bushy.
Let $\h T$ be the set of $\sigma\in T$
such that $A$ is $q$-small over every 
string in $[\eta,\sigma]$.
Then $T\setminus \h T$ is $q$-small over 
every $\sigma\in \h T$.  
\end{enumerate}
\end{lemma}
\begin{proof}
For item (1).
Suppose finite $p$-bushy over $\eta$ tree $T_B$  witnesses the $p$-big of $[B]^\preceq$
over $\eta$.
Consider the set $\t T\subseteq T_B$
by delete those node $\sigma$ so that some proper prefix of $\sigma$
already lies in $[B]^\preceq$.
Clearly $\t T$ is a tree rooted at $\eta$
and $\ell(\t T)\subseteq B$.
The point is $\t T$ is $p$-bushy.
To see this, note that for every $\sigma\in \t T$:
\begin{itemize}
\item
either   $\sigma\in B$ 
so all its immediate  successors are deleted;
\item or $\sigma\notin B$ and no immediate successor of $\sigma$ 
is deleted.
\end{itemize}
Thus $\t T$ is a $p$-bushy over $\eta$ tree witnessing the $p$-big of $B$ over $\eta$.

For item (2).
Suppose other wise $T\setminus \h T$ 
is $q$-big over some $\sigma\in \h T$.
Since trees are downward closed (up to its root),
there is a prefix free set $\h B\subseteq T$
so that $T\setminus \h T = [B]^\preceq$
(so every proper prefix of strings in $B$ is still in $\h T$).
By item (1) and the otherwise hypothesis,
 $B$ is $q$-big over $\sigma$.
 By definition of $\h T$,
 for every $\tau\in B$,
 $A$ is $q$-big over either $ \tau$ or some of its proper prefix.
 But proper prefix of $B$ is still in $\h T$,
 so (by definition $\h T$)
it must be the case $A$ is $q$-big over $ \tau$.
Now we have shown that $A$ is $q$-big over every $\tau\in B$,
combine with $q$-big of $B$ over $\sigma$
(by bushy tree combinatorial Lemma \ref{mhs-lembushyconcatenation}),
we have $A$ is $q$-big over $\sigma $, a contradiction to 
$\sigma\in \h T$.

\end{proof}

\subsection{Proof of Lemma \ref{mhs-lemextkey}}
\label{mhs-seclemext}
\ \\
\noindent\textbf{Intuition.}
It's natural to look at the behaviour of $\Psi$
by considering for each $n\in\omega $ and $V\subseteq 2^n$
\begin{align}\nonumber
\text{the set $\Psi^{-1}(V)$ of $\tau$
such that $\Psi^\tau\uhr n\in V$}.
\end{align}
Recall, say Sacks's result~\cite{Sacks1963} which says that if 
a positive (Lebesgue) measure of reals 
computes $D\in 2^\omega$, then $D $ is computable.
Similar things happen here.
We would like to measure how ``many"
strings $\tau\in  \cT\cap [\sigma]^\preceq$
are there so that $(\Psi^\tau\uhr n)\downarrow\in V$.
Where 
\begin{align}\nonumber
&\text{``many" is not measured by 
number of such $\tau$,}\\ \nonumber
&\text{ but in terms of their bushiness.}
\end{align}
For instance,
in the extreme case that 
each level $n\in\omega$ admits a unique 
string $\rho_n\in 2^n$ so that 
``many" strings in $\cT$ is mapped (via $\Psi$) to 
$\rho_n$ (in which case $n\mapsto \rho_n$ will be computable and $\rho_n\prec\rho_{n+1}$ for all $n\in\omega$),
then there would be an extension $d$ of $(\cT,T)$
so that for every $X\in [d]$, either $\Psi^X = \cup_n\rho_n$
or $\Psi^X$ is non total.
To characterize the notion of ``many", we define,
for computable function  $q\in\omega^\omega$, 
\begin{align}
&\text{the collection
$
\Ld_{ n,q}^\sigma
$ of $V\subseteq 2^n$ so that }\\ \nonumber
&\text{$\Psid(V)\cap \cT$ is $q$-big over $\sigma$.}
\end{align}
The collection of the index function $q$ for which $V\in \Ld_{n,q}$
is seen as a ``measure" of $\Psi^{-1}(V)$.
Indeed, the bushy tree combinatorial Lemma \ref{mhs-lembushymeasure} shows that 
this ``measure" does behave like a  measure.

Let function $\h p: \omega\ni \ell\mapsto \sqrt{p(\ell)q(\ell)}$.
We may assume
\begin{align}\label{mhs-eqhyppq}
p>10N_h\h p
\end{align}
otherwise extend the stem $\eta$
\footnote{The assumption (\ref{mhs-eqhyppq}) should 
be $p(\ell)>10N_h(\ell)\h p(\ell)$ for all $\ell>|\eta|$;
but we can alter $p,\h p\uhr |\eta|$ to achieve (\ref{mhs-eqhyppq})
and note that 
their definition on   domain $|\eta|$ does not affect
their being a witness for condition of $(\cT,T)$.} to achieve
this.
In order that $\Psi^G\geq_T G$, it's desirable 
that $\Psi^X$ splits a lot on $X\in [\cT]$.
Therefore it makes sense to derive the following Lemma
which is  Lu Liu~\cite[Lemmas~3.4 and~3.6]{Liu2019}.
\begin{lemma}[$N$-split for one,  Lu Liu~\cite{Liu2019} Lemmas~3.4 and~3.6]
\label{mhs-lemkey}
Suppose there is no extension of 
$(\cT,T)$ satisfying
the ``non total or  computable" clause of
 $\mcal R_\Psi$.
For every $\ell>|\eta|$,  let $N:=2+ [\log_2 |T\cap \omega^\ell|]$,
we have: for every $\sigma\in T\cap \omega^\ell$,
there are infinitely many $n\in\omega$
such that  $\Ld^\sigma_{n,4\h p}$
contains at least $N $ many nonempty 
mutually disjoint members.

\end{lemma}
\begin{proof}
Suppose otherwise
(witnessed by $\ell$ and $\sigma\in T\cap \omega^\ell$),
for some $\t n\in\omega$:
 \begin{align}
 \label{mhs-otherwisehyplemkey}
& \text{$\Ld^\sigma_{n,4\h p}$
does not admit  $N $ many }\\ \nonumber
&\text{nonempty 
mutually disjoint members for all $n\geq \t n$.}
\end{align}
For each $n\geq \t n$, consider the set $W^\sigma_{n,4\h p}$
of $\rho\in 2^n$ so that
\begin{align}\nonumber
\text{the set $\Psid(\rho)\cap S$
is $4\h p$-big over $\sigma$.}
\end{align}
 i.e.,
$\{\rho\}$ is a member of $\Ld_{n,4\h p}^\sigma$.
Clearly, by the otherwise hypothesis,
\begin{align}\label{mhs-eqboundW}
|W^\sigma_{n,4\h p}|< N\text{ for all but finitely many }n\in\omega.
\end{align}
It is easy to see that 
\begin{claim}\label{mhs-claim0}
We have
\begin{enumerate}
\item The set
$W^\sigma_{n,4\h p}$ is c.e. uniformly in $n$;
\item The set $\bigcup_{n\geq \t n} W^\sigma_{n,4\h p}$
is downward closed. i.e., For each $n\in\omega$,
$$ W^\sigma_{n+1,4\h p}\subseteq [W^\sigma_{n,4\h p}]^\preceq.$$

\end{enumerate}
\end{claim}
\begin{proof}
Item (1) is trivial since whether a finite set of strings is $\h p$-big over $\sigma$ is decidable.
Item (2) is trivial since the same set witnessing $\rho\in W^\sigma_{n+1,4\h p}$ also witnesses
$\rho\uhr n \in W^\sigma_{n ,4\h p}$.
\end{proof}

\emph{How to use (\ref{mhs-eqboundW}).}
Now in  the extreme case that 
\begin{align}\nonumber
\text{$\Psi^X\in \bigcap_{n\geq \t n}[W^\sigma_{n,4\h p}]$ 
for all $X\in [T]$,}
\end{align} we are done since (by (\ref{mhs-eqboundW})
and Claim \ref{mhs-claim0})
every member of $\bigcap_{n\geq \t n}[W^\sigma_{n,4\h p}]$ is computable
\footnote{Every member of $\bigcap_{n\geq\t n}[W^\sigma_{n,4\h p}]$
admits a bounded enumeration and is therefore computable.
In  this extreme  cases, the condition $(\cT\cap [\sigma]^\preceq,T\cap [\sigma]^\preceq)$
is an extension of $(\cT,T)$ forcing the ``$\Psi^G$ is computable" clause of requirement $\mcal R_\Psi$. 
}.
Although such scenario is not for sure, a key observation is that 
\begin{align}\label{mhs-eq2}
\text{the $\Psid$-pre-image of the complement of $\cap_n [W^\sigma_{n,4\h p}]$
is somewhat small.}
\end{align}
This enables us to extend the condition to force 
\begin{align}\nonumber
\Psi^G\text{ is total }\rightarrow 
\Psi^G\in \bigcap_{n\geq \t n}[W^\sigma_{n,4\h p}].
\end{align}
\begin{claim}[Key observation]
\label{mhs-claimkey}
For all but finitely many $n\in\omega$,
 the set $$\Psid(2^n\setminus W^\sigma_{n,4\h p})\cap \cT$$
is $8N\h p$-small over $\sigma$.
\end{claim}
\begin{proof}
Let $n\geq \t n$ (recall the otherwise hypothesis (\ref{mhs-otherwisehyplemkey}) of Lemma \ref{mhs-lemkey}).
Suppose
\begin{align}
\text{ $\Psid(2^n\setminus W^\sigma_{n,4\h p})\cap \cT$ is $4\h p$-big over $\sigma$
}
\end{align}
otherwise we are done.
 Let $V_0\subseteq 2^n\setminus W^\sigma_{n,4\h p}$
 be the smallest (in the sense of subset) nonempty set so that 
 $\Psid(  V_0)\cap \cT$ is $4\h p$-big over $\sigma$.
 The key observation here is that 
 \begin{align}\label{mhs-eqkeyobs0}
\text{ $\Psid(V_0)\cap \cT$ is $8\h p$-small over $\sigma$.}
 \end{align}
 Because take an arbitrary $\rho\in V_0$,
 \begin{itemize}
 \item 
 since $\rho\notin W^\sigma_{n,4\h p}$,
 $\Psid(\rho)\cap \cT$ is $4\h p$-small over $\sigma$;
 \item by smallest of $V_0$, $\Psid(V_0\setminus \{\rho\})\cap \cT$
 is $4\h p$-small over $\sigma$.
 \end{itemize}
 Therefore, by bushy tree combinatorial Lemma \ref{mhs-lembushymeasure},
 (\ref{mhs-eqkeyobs0}) follows.
 Now similarly as how we choose $V_0$,
 let $V_1\subseteq 2^n\setminus (V_0\cup W^\sigma_{n,4\h p})$
 be the smallest nonempty set so that 
 $\Psid(  V_1)\cap \cT$ is $4\h p$-big over $\sigma$.
 Similarly as  (\ref{mhs-eqkeyobs0}),
 we have $\Psid(V_1)\cap \cT$ is $8\h p$-small over $\sigma$.
 Keep doing this, in the end, we obtain
 a partition $V_0,\cdots, V_{N_0}$ of $2^n\setminus W^\sigma_{n,4\h p}$
 such that 
 \begin{align}\label{mhs-eq0}
&\text{ $\Psid(V_m)\cap \cT$
 is $8\h p$-small over $\sigma$ for all $m\leq N_0$;}
 \\ \label{mhs-eq1}
 &\text{$\Psid(V_m)\cap \cT$
 is $4\h p$-big over $\sigma$ for all $m< N_0$. }
 \end{align}
 By the otherwise hypothesis
 (of Lemma \ref{mhs-lemkey}) and (\ref{mhs-eq1}), we have $N_0<N$.
Therefore, combine (\ref{mhs-eq0}) with  bushy tree combinatorial Lemma \ref{mhs-lembushymeasure},
 we have 
 \begin{align}\nonumber
\text{$\Psid(2^n\setminus W^\sigma_{n,4\h p})\cap \cT$
is $8N\h p$-small over $\sigma$.}
\end{align}
Thus we are done.
\end{proof}
\emph{What else do we need to establish 
(\ref{mhs-eq2}).}
Claim \ref{mhs-claimkey}
is one step away from our 
desired middle target (\ref{mhs-eq2}), namely  the set 
$$ \bigg(\bigcup_{n\geq \t n}\Psid(2^n\setminus W^\sigma_{n,4\h p})\bigg)\cap \cT 
\text{ is somewhat small over $\sigma$.}$$
Usually, each set being $8N\h p$-small does not mean
their union is also $8N\h p$-small. 
However, note that in the extreme case that $S$ is pruned and $\Psi^X$ is total 
for all $X\in [\cT]$,
then the $\Psid$-pre-image of
 $ \bigcup_{n\geq \t n}(2^n\setminus W^\sigma_{n,4\h p}) $
 (in $\cT$)
being $8N\h p$-big over $\sigma$, say witnessed by the $8N\h p$-big
(over $\sigma$) set $B\subseteq \cT\cap [\sigma]^\preceq$,
implies that there   are sufficiently large 
$\h n,\h\ell\in\omega$ so that
\begin{align}\nonumber
\text{ for every $\tau\in \cT\cap\omega^{\h \ell} \cap [B]^\preceq$,
$(\Psi^\tau\uhr \h n)\downarrow\notin W^\sigma_{\h n,4\h p}$.}
\end{align}
This is a contradiction to Claim \ref{mhs-claimkey}
(witnessed by $\h n$) since $\cT\cap\omega^{\h \ell} \cap [B]^\preceq$ is $8N\h p$-big over $\sigma$
\footnote{Since $8N\h p<p$ (recall (\ref{mhs-eqhyppq})) and $\cT$ is $p$-bushy,
by bushy tree combinatorial Lemma \ref{mhs-lembushyconcatenation}, $\cT\cap\omega^{\h \ell} \cap [B]^\preceq$ is $8N\h p$-big over $\sigma$.
}.
On the other hand, there can't be too many paths in $[S]$ 
making $\Psi^X$ non total otherwise we can extend the condition
to force the ``non total" clause of the requirement.
More precisely,
\begin{claim}[Claim \ref{mhs-claimkey} slightly improved]
\label{mhs-claimkey2}
The following
set is $(8N\h p+q)$-small over $\sigma$,
$$\bigg(\bigcup_{n\geq \t n}\Psid(2^n\setminus W^\sigma_{n,4\h p})\bigg)\cap \cT. $$

\end{claim}
\begin{proof}
Suppose otherwise
the set is $(8N\h p+q)$-big over $\sigma$, say containing
the $(8N\h p+q)$-big (over $\sigma$) prefix free finite set $B\subseteq \cT$.
Let $\h n\in\omega$ be sufficiently large
so that for every $X\in [B]$
\footnote{For each $\tau\in B$,
let $n_\tau$ so that $(\Psi^\tau\uhr n_\tau)\downarrow\notin W^\sigma_{n_\tau,4\h p}$
and let $\h n$ be larger than all $(n_\tau:\tau\in B)$.
},
\begin{align}\label{mhs-eq4}
(\Psi^X\uhr \h n)\downarrow\rightarrow \Psi^X\uhr \h n\notin W^\sigma_{\h n,4\h p}.
\end{align}
By bushy tree combinatorial Lemma \ref{mhs-lembushymeasure},
$B\cap T$ is $8N\h p$-big over $\sigma$.
Now for each $\tau\in B$, consider
the set  of 
$\h\tau\in \cT\cap [\tau]^\preceq$
such that $(\Psi^{\h\tau}\uhr \h n)\downarrow$
\begin{align}\nonumber
 \text{ which is $  \cT\cap [\tau]^\preceq\cap \Psid(2^{\h n})$.}
\end{align}
Note that there must be some 
$\tau^*\in B\cap T$ so that 
\begin{align}\label{mhs-eq5}
\text{the set
$ \cT\cap [\tau^*]^\preceq\cap \Psid(2^{\h n})$
is not $8N\h p$-big over $\tau^*$}
\end{align}
To see this, suppose such $\tau^*$ does not exist.
Then consider the union of the set (\ref{mhs-eq5})$_\tau$
over $\tau\in B\cap T$,
which by $8N\h p$-big over $\tau$
of the set (\ref{mhs-eq5})$_\tau$
and by $8N\h p$-big over $\sigma$ of the set $B\cap T$,
is $8N\h p$-big over $\sigma$
(recall bushy tree combinatorial Lemma \ref{mhs-lembushyconcatenation}).
However,  combine 
(\ref{mhs-eq4}) and definition 
of the set (\ref{mhs-eq5})$_\tau$,
this union
is a subset of 
$$
\Psid(2^{\h n}\setminus W^\sigma_{\h n,4\h p})\cap \cT,
$$
a contradiction to Claim \ref{mhs-claimkey}.

Consider the set $\h T$ of $\h\tau\in T\cap [\tau^*]^\preceq$
so that 
$$
\text{the set $ \cT\cap [\tau^*]^\preceq\cap \Psid(2^{\h n})$
is  $8N\h p$-small over every string in  $[\tau^*,\h\tau]$.
}
$$
By bushy tree combinatorial Lemma \ref{mhs-lembushyprune} and \ref{mhs-lembushymeasure}
(and since $p>8N\h p+2q$),
$\h T$ is a 
 pruned tree (rooted at $\tau^*$)  
such that $\cT\setminus \h T$
is $(8N\h p+q)$-small over every $\h\tau\in \h T$.
But $(\cT\cap [\tau^*]^\preceq, \h T)$
is an extension of $(\cT,T)$
that forces $\Psi^G$ to be non total
(check that $\tau^*, \h p := p, \h q:= (8N\h p+q)$ 
witnesses that $(\cT\cap [\tau^*]^\preceq, \h T)$ is a condition),
a contradiction to the hypothesis of Lemma \ref{mhs-lemkey}.

\end{proof}

Now Claim \ref{mhs-claimkey2} has 
established (\ref{mhs-eq2}), consider the set $\h T$ of $\tau\in T\cap [\sigma]^\preceq$
so that 
the following
set is $(8N\h p+q)$-small over every string in $[\sigma,\tau]$,
$$\bigg(\bigcup_{n\geq \t n}\Psid(2^n\setminus W^\sigma_{n,4\h p})\bigg)\cap \cT. $$
By Claim \ref{mhs-claimkey2} and using 
bushy tree combinatorial Lemma \ref{mhs-lembushyprune} and \ref{mhs-lembushymeasure},
we have $\h T$ is a pruned tree rooted at $\sigma$ so that 
$\cT\setminus \h T$ is $(8N\h p+2q)$-small over every $\tau\in \h T$.
Clearly $(\cT\cap [\sigma]^\preceq,\h T)$ is a condition
(witnessed by $\sigma, p$ and $8N\h p+2q$)
such that every $X\in [\h T]$ satisfies $$
\Psi^X\text{ is non total or }\Psi^X\in \cap_{n\geq \t n}[W^\sigma_{n,4\h p}].
$$
This is a contradiction to the hypothesis of Lemma \ref{mhs-lemkey}.
Thus we are done proving Lemma \ref{mhs-lemkey}.

\end{proof}

Lemma \ref{mhs-lemkey} entails 
$N$ many splits for one element of $T\cap \omega^\ell$.
The following lemma entails $2$ splits for all elements of $T\cap \omega^\ell$.
\begin{lemma}[$2$-split for all]
\label{mhs-lemkeyforall}
Suppose there is no extension of 
$(\cT,T)$ satisfying
the ``non total or  computable" clause of
 $\mcal R_\Psi$.
For every $\ell>|\eta|$,   
there are infinitely many $n\in\omega$
such that  for some partition $V_0,V_1$ of $2^n$,
$\Psid(V_i)\cap T$
is $ \h p$-big over $\sigma$ for all $i\in 2$
and all $\sigma\in T\cap \omega^\ell$.

\end{lemma}
\begin{proof}
Given $\t n\in\omega$, we show the existence of a desired $n $ with $n>\t n$.
Let $N:=2+[ \log_2 |T\cap \omega^\ell|]$.
For each $\sigma\in T\cap \omega^\ell$,
let $n_\sigma>\t n$
and mutually disjoint sets
$V_{\sigma,0},\cdots, V_{\sigma,N-1}\in \Ld^\sigma_{n_\sigma,4\h p}$
be promised by Lemma \ref{mhs-lemkey}.
Since $4\h p>2\h p+q$,
by bushy tree combinatorial Lemma \ref{mhs-lembushymeasure} item (1), for all $\sigma\in T\cap \omega^\ell$
and all $\h N<N$,
\begin{align}\nonumber
\text{the set $\Psid(V_{\sigma,\h N})\cap T$ is
$2\h p$-big over $\sigma$ .
}
\end{align}

We firstly extend $V_{\sigma,\h N}$ to an identical length
 $n $ where $ n$ is any integer greater than $ n_\sigma$ for all $\sigma\in T\cap \omega^\ell$.
Suppose 
\begin{align}\nonumber
\text{set $B_{\sigma, \h N}\subseteq T$ witnesses $2\h p$-big over $\sigma$
of $\Psid(V_{\sigma,\h N})\cap T$.
}
\end{align}
Note that 
for every $\tau\in B_{\sigma,\h N}$,
we may assign a $2\h p$-big over $\tau$ set $B_{\tau,\h N}\subseteq T$
so that $(\Psi^{\h\tau}\uhr n )\downarrow$
for all $\h\tau\in B_{\tau,\h N}$
(otherwise there would be an extension
of $(\cT, T)$ forcing $\Psi^G$ to be non total, a contradiction
to hypothesis of this lemma).
In a word,  for all $\sigma\in T\cap \omega^\ell$
 and all $\h N<N$, let $[V_{\sigma,\h N}]^{=n}:= 2^n\bigcap [V_{\sigma,\h N}]^\preceq$
 (and similarly for other such notation)
 $$\text{the set }\Psid( [V_{\sigma,\h N}]^{=n})\cap  T
 \text{ is }2\h p\text{-big over $\sigma$}.$$
So by bushy tree combinatorial Lemma \ref{mhs-lembushymeasure} item (1),
for every 2-partition of $[V_{\sigma,\h N}]^{=n}$,
the set $\Psid( \text{some part})\cap  T$
is $\h p$-big over $\sigma$.
Therefore, if we partition $[V_{\sigma,\h N}]^{=n}$ into two parts uniformly randomly,
then for each $i\in 2$, 
\begin{align}
\mathbb P\bigg(\text{$\Psid( \text{the $i^{th}$ part} )\cap T$ is
$\h p$-small over $\sigma$}\bigg) \leq 1/2.
\end{align}
Thus, by mutually disjoint of $(V_{\sigma,\h N}:\h N<N)$,
  let $V_0,V_1$ be a uniformly random partition of $2^n$, we have
  for every $\sigma\in T\cap \omega^\ell$ and every $i\in 2$,
\begin{align}\nonumber
\mathbb P\bigg(\text{$\Psid(V_i)\cap T$ is
$\h p$-small over $\sigma$}\bigg) \leq 2^{-N}.
\end{align}
Thus, by Borel-Cantelli lemma,
\begin{align}\label{mhs-eq40}
&\mathbb P\bigg((\exists \sigma\in T\cap \omega^\ell, i\in 2)
\ \ \ \text{$\Psid(V_i)\cap T$ is
$\h p$-small over $\sigma$}\bigg)\\ \nonumber
 \leq &2|T\cap \omega^\ell|\cdot 2^{-N}<1.
\end{align}
The last inequality follows by our setting for $N$.
This verifies the conclusion of \Cref{mhs-lemkeyforall}.

\end{proof}
\begin{remark}\label{mhs-remark0}
This, (\ref{mhs-eq40}),  is why we need the 
number of splits in \Cref{mhs-lemkey}
to be $>\log_2|T\cap \omega^\ell|$
\footnote{
Since $\log_2|T\cap \omega^\ell|\leq N_h(\ell)$,
together with (\ref{mhs-eqhyppq}),
it explains why we need 
$p(\ell)>N_h(\ell)q(\ell)$.
The reason we need $p/(qN_h^k)\rightarrow\infty$
is because our next functions $p,q$ 
may be $\sqrt{pq},2q$. }.
\end{remark}

Repeatedly applying Lemma \ref{mhs-lemkeyforall}, we have
\begin{lemma}
[Repeating Lemma \ref{mhs-lemkeyforall}]
\label{mhs-lemkey2}
Suppose there is no extension of 
$(\cT,T)$ satisfying
the ``non total or  computable" clause of
 $\mcal R_\Psi$.
For every $\ell>|\eta|$,
there are infinitely many $n\in\omega$,
mutually disjoint sets $(U_\sigma\subseteq 2^n:\sigma\in T\cap \omega^\ell)$
 and a finite $\h p$-bushy
tree $T_\sigma\subseteq T$
rooted at $\sigma$ for each $\sigma\in T\cap \omega^\ell$
such that $(\Psi^\tau\uhr n)\downarrow\in U_\sigma$
for all $\tau\in \ell(T_\sigma)$ and all $\sigma\in T\cap \omega^\ell$.

\end{lemma}
\begin{proof}
Given $\t n\in\omega$, we prove the existence of a desired $n\in\omega$
such that $n>\t n$.
A first application of Lemma \ref{mhs-lemkeyforall} provides
an $n_0>\t n$,
a partition $(V_{0,i}:i\in 2)$ of $2^{n_0}$
and a finite $\h p$-bushy tree $T_{0,\sigma,i}\subseteq T$
rooted at $\sigma$
(for each $\sigma\in T\cap \omega^\ell$ and each $i\in 2$)
such that $(\Psi^\tau\uhr n_0)\downarrow \in V_{0,i}$
for all leave $\tau$ of $T_{0,\sigma,i}$ (and all $\sigma\in T\cap \omega^\ell$
and all $i\in 2$).
We may assume that $\ell(T_{0,\sigma, i})$ are in the same level,
say $\ell_0\in\omega$ otherwise extend the trees (within $T$) to achieve so.

A second application of Lemma \ref{mhs-lemkeyforall}
(with respect to $T\cap \omega^{\ell_0}$)
provides an $n_1>n_0$,
a partition $(V_{1,i}: i\in 2)$ of $2^{n_1}$
and a finite $\h p$-bushy tree $T_{1,\sigma, i}\subseteq T$
rooted at $\sigma$ (for each $\sigma\in T\cap \omega^{\ell_0}$
and each $i\in 2$) such that 
$(\Psi^\tau\uhr n_1)\downarrow \in V_{1,i}$
for all leave $\tau$ of $T_{1,\sigma,i}$ (and all $\sigma\in T\cap \omega^{\ell_0}$
and all $i\in 2$).

Let's take a pause to see what these construction is doing.
Note that depending on which $V$-set $\Psi^\tau\uhr n_1$ locates,
there are four possibilities,
 namely $$V_\rho:= [V_{0,\rho(0)}]^{=n_1}\cap [V_{1,\rho(1)}]^{=n_1} $$
for each $\rho\in 2^2$. 
For each possibility $\rho\in 2^2$,
the $\Psid$-pre-image of $V_\rho$
over $\sigma$ contains a $\h p$-bushy tree $T_{\sigma,\rho}$, namely:
 \begin{align}\nonumber
\text{the union of $T_{0,\sigma,\rho(0)}$
and $(T_{1,\tau,\rho(1)}:\tau\in \ell(T_{0,\sigma,\rho(0)}))$.
}
\end{align}
The point is, for every $\sigma\in T\cap \omega^\ell $ and every
$\rho\in 2^2$,   we have
$$
(\Psi^\tau\uhr n_1)\downarrow\in 
V_\rho\text{ for all }\tau\in \ell(T_{\sigma,\rho}). 
$$
In the case $|T\cap \omega^\ell| = 4$, we are done now 
since we can choose distinct possibilities $(\rho_\sigma:\sigma\in T\cap \omega^\ell)$
for each $\sigma$ so that 
the mutually disjoint sets $(V_{\rho_\sigma}:\sigma\in T\cap \omega^\ell)$
and $\h p$-bushy trees $(T_{\sigma,\rho_\sigma}:\sigma\in T\cap \omega^\ell)$
witness the conclusion of this lemma.
For the general case of $|T\cap \omega^\ell| $,
the proof proceeds similarly. Thus we are done.

\end{proof}

We are now ready to prove Extension Lemma 
\ref{mhs-lemextkey}.

\noindent \emph{Remaining issues. }
Suppose there is no extension forcing 
the ``non total or computable" clause of $\mcal R_\Psi$
otherwise we are done.
Lemma \ref{mhs-lemkey2} provides 
a $\h p$-bushy pruned tree $\h T \subseteq T$
(rooted at $\eta$)
so that $\Psi: [\h T ]\ni X\mapsto \Psi^X$ is 
injective.
However, we cannot simply take $(\cT, \h T)$
as a desired extension of $(\cT,T)$
since 
\begin{itemize}
\item  $\cT\setminus \h T$ is not small enough;
\item The assignment $(U_\sigma:\sigma\in T\cap \omega^\ell,\ell\in\omega)$
given by Lemma \ref{mhs-lemkey2} is not effective.
\end{itemize}
To overcome these,
we construct  a strong c.e. tree $\h \cT \subseteq \cT$
that is $\h p$-bushy 
and on which  $\Psi$ split enough.

\noindent\textbf{Constructing $\h\cT $: Step $0$.}
Put $\eta$ into $\h\cT$
(i.e., $\h\cT_0:= \{\eta\}$); pick an arbitrary 
$\ell_\eta>|\eta|$, consider
the set $A_\eta:= \cT\cap \omega^{\ell_\eta}$,
which is the set of candidates 
of $\h\cT\cap \omega^{\ell_\eta}$.
Wait for a moment that, roughly speaking,
\begin{align}\label{mhs-eq6}
&\text{ Lemma \ref{mhs-lemkey2}
happens  to  sufficiently  many }\\ \nonumber
&\text{ 
elements of $A_\eta$
(as it happens to $T\cap \omega^\ell$).
}
\end{align}
That is,
for 
\begin{itemize}
\item some  finite  $(p-q)$-bushy  tree  (rooted at $\eta$)
with $\ell(\cT_\eta)\subseteq A_\eta$ (so $\cT_\eta\subseteq \cT$)
and with $A_\eta\setminus \ell(\cT_\eta)$ being $q$-small over $\eta$;
\item some $\h p$-bushy finite trees $(T_\sigma:\sigma\in \ell(\cT_\eta))$
with $T_\sigma\subseteq \cT$ rooted at $\sigma$ respectively
and with $  \ell(T_\sigma) $
lying in one level, namely $\ell_\sigma$;
\item some $n_\eta\in\omega$ and mutually disjoint set $(U_\sigma\subseteq 2^{n_\eta}:\sigma\in \ell(\cT_\eta))$, 

\end{itemize}
we have (at this moment):
$$
\text{ for every
}\sigma\in \ell(\cT_\eta)  \text{ and every }\tau\in \ell(T_\sigma), \Psi^\tau\uhr n_\eta\in U_\sigma.
$$
The key point is that\footnote{Note that unlike Lemma \ref{mhs-lemkey2},
$\cT_\eta, T_\sigma$ are not necessary subset of $T$ but that of $\cT$.}
\begin{align}\nonumber
\text{ Lemma \ref{mhs-lemkey2} does guarantee 
such an event.}
\end{align}
Call this  Lemma \ref{mhs-lemkey2}\emph{ happens }
to $(\eta,A_\eta)$. Let $\h\cT_1$
be 
\begin{align}\nonumber
\text{the union of  }\cT_\eta\text{ and }(T_\sigma:\sigma\in \ell(\cT_\eta)).
\end{align}
Declare $A_\eta\setminus \ell(\cT_\eta)$ leaf of $\h\cT$
(above these strings $\h\cT$ will never grow).

Note that the construction of $\cT_1$ is effective
(no information of $T$ is concerned but that of $\cT$).
Moreover, by mutually disjoint of $(U_\sigma:\sigma\in\ell(\cT_\eta))$,
 for any $X\in [\ell(\cT_1)]$,
\begin{align}\nonumber
\text{$X\uhr \ell_\eta$ is computable
given $\Psi^X\uhr n_\eta$ (which must converge).}
\end{align}
We refer to the above procedure
as \emph{addressing} $(\eta,A_\eta)$.
For each 
$\sigma\in \ell(\cT_\eta)$ 
and set $A_\sigma := \ell(T_\sigma)$,
declare these pairs \emph{receiving attention}.
The next step will address one of these
pairs.
\textit{End of Step 0.}

The point is, we need \emph{not}
addressing these pairs simultaneously.
In step 0, we do need to grow 
$\h\cT$ above each selected candidates
$\sigma$
\footnote{These are $\sigma\in \ell(\cT_\eta)$.}
simultaneously
since this is key for decoding $X\uhr\ell_\eta$ via $\Psi^X$.
Moreover, for each pair $(\sigma,A_\sigma)$,
we do need to grow $\h\cT$ above each selected candidates
in $A_\sigma$
simultaneously, 
but we do not need several pairs to grow simultaneously.
Therefore, in Step 1, 
we simply wait for a moment 
that Lemma \ref{mhs-lemkey2} happens to some   attention receiving pair
$(\sigma,A_\sigma)$
and grow the corresponding tree above 
all  selected candidates in $A_\sigma$.
More precisely,

\noindent\textbf{Constructing $\h\cT $: Step $1$.}
Wait for a moment that
for some pair $(\sigma, A_\sigma)$ receiving attention at this stage,
 Lemma \ref{mhs-lemkey2} happens to $(\sigma,A_\sigma)$.
 That is,
 for 
\begin{itemize}
\item some   finite $(\h p-q)$-bushy tree $\cT_\sigma $ (rooted at $\sigma$)
with $\ell(\cT_\sigma)\subseteq A_\sigma$ (so $\cT_\sigma\subseteq \cT$)
and with $A_\sigma\setminus \ell(\cT_\sigma)$ being $q$-small
over $\sigma$;
\item some $\h p$-bushy finite trees $(T_{\t\sigma}:\t\sigma\in \ell(\cT_\sigma))$
with $T_{\t\sigma}\subseteq \cT$ rooted at $\t\sigma$ respectively
and with $  \ell(T_{\t\sigma}) $
lying in one level, namely $\ell_{\t\sigma}$;
\item some $n_{\sigma}\in\omega$ and mutually disjoint set $(U_{\t\sigma}\subseteq 2^{n_\sigma}:\t\sigma\in \ell(\cT_\sigma))$, 

\end{itemize}
we have (at this moment):
$$
\text{ for every
}\t\sigma\in \ell(\cT_\sigma)  \text{ and every }\tau\in \ell(T_{\t\sigma}), \Psi^\tau\uhr n_\sigma\in U_{\t\sigma}.
$$
Let $\h\cT_2$
be 
\footnote{The set $A_\sigma $ is already in $\cT_1$,
this is a bit different than Step 0.
So is $\cT_\sigma$
since this set contains prefix of $A_\sigma$.}
\begin{align}\nonumber
\text{the union of  }\h\cT_1\text{ and }(T_{\t\sigma}:\t\sigma\in \ell(\cT_\sigma)).
\end{align}
Declare $A_\sigma\setminus\ell(\cT_\sigma)$
  leaves of $\h\cT$.
\textit{End of Step 1.}

Again, for every $X\in [\ell(\cT_1)]\cap [\ell(\cT_\sigma)]$,
$X\uhr \ell_\sigma$ is computable from $\Psi^X\uhr n_\sigma$.

\noindent\textbf{Constructing $\h\cT $:  Step $t$.}
\begin{itemize}
\item Wait for a moment that  Lemma \ref{mhs-lemkey2} happens to
some pair $(\sigma,A_\sigma)$
receiving attention,
witnessed by finite $(\h p-q)$-bushy trees $\cT_\sigma$
and $\h p$-bushy  trees $(T_{\t\sigma}:\t\sigma\in\ell(\cT_\sigma))$  with $T_{\t\sigma}$ rooted at $\t\sigma$. 
\item Then define $\cT_\sigma, (T_{\t\sigma}:\t\sigma\in\ell(\cT_\sigma))$ as in Step 1 and 
Then add $(T_{\t\sigma}:\t\sigma\in\ell(\cT_\sigma))$ to $\h\cT_{t-1}$ obtaining $\h\cT_t$.

\item Declare $A_\sigma\setminus \ell(\cT_\sigma)$
leaves of $\h\cT$.
\item For each $\t\sigma\in \ell(\cT_\sigma)$, set $A_{\t\sigma}:= \ell(T_{\t\sigma})$
and declare $(\t\sigma, A_{\t\sigma})$ receiving attention.
\end{itemize}
Define 
\begin{align}\label{mhs-eqdefS}
\text{$\h\cT:= \cup_t\h\cT_t$.
}
\end{align}
\noindent\textbf{Verification.}
By construction of $\h\cT$, we obviously have:
\begin{claim}\label{mhs-claimpropertyS}
The following holds:
\begin{enumerate}
  \item $\h\cT$ is $\h p$-bushy (since whenever it grows it grows a $\h p$-bushy tree);
  \item $\h\cT$ is \strongcomp.
  \item The function $\h p,2q$ satisfies (\ref{mhs-eqhyppq0}).
\end{enumerate}
\end{claim}
\begin{proof}
Item (1) is because,
since whenever we grow $\h\cT$, we grow a $\h p$-bushy tree.

For item (2): We need to show
$\h\cT_t\setminus\h\cT_{t-1}\subseteq [\ell(\h\cT_{t-1})]^\preceq$.
But  $\h\cT_t\setminus\h\cT_{t-1}
\subseteq [A_\sigma]^\preceq$ for some string $\sigma$
so that $(\sigma, A_\sigma)$ receives attention at step $t-1$.
While it's easy to see that 
if $(\sigma, A_\sigma)$ receives attention 
at step $t-1$,
then $A_\sigma\subseteq \ell(\h\cT_{t-1})$.

Item (3) is trivial (recall $\h p = \sqrt{pq}$).

\end{proof}

\begin{claim}\label{mhs-claimforceR}
For every $X\in [\h\cT]$, $\Psi^X\geq_T X$.
\end{claim}
\begin{proof}
For every $X\in [\h\cT]$,
there must be an infinite sequence $\sigma_0=\eta\prec\sigma_1\prec\cdots$
of prefix of $X$ such that for some set $A_{\sigma_n}$,
 the pair $(\sigma_n, A_{\sigma_n})$
receives attention at some point
and has been addressed
so $\cT_{\sigma_n}$
and $(U_{\t\sigma}:\t\sigma\in \ell(\cT_{\sigma_n}))$ are defined.
Note that for every $\t\sigma\in\ell(\cT_{\sigma_n})$,
every $X\in [\h\cT]\cap [\t\sigma]$, $$(\Psi^X\uhr n_{\sigma_n})\downarrow\in U_{\t\sigma }.$$
Since $(U_{\t\sigma}:\t\sigma\in \ell(\cT_{\sigma_n}))$ 
are mutually disjoint 
and  $\sigma_{n+1}$ is among $\ell(\cT_{\sigma_n})$,
we can compute $\sigma_{n+1}$ from $\Psi^X$.
\end{proof}


\noindent\emph{Smallness of leaves of $\h S$.}
There are two types of leaves of $\h S$,
\begin{itemize}
\item those that are declared to be leaves
(denote this set of leaves  as $L_d$);
\item the
others (denote this set of leaves as $L_o$)
which is the union of $A_\sigma$
so that $(\sigma,A_\sigma)$ receives attention
but is not addressed.
\end{itemize}
\noindent 
Note that for every pair $(\sigma, A_\sigma)$
that ever receives attention,
if $\sigma\in T$,
then there must be a moment that Lemma \ref{mhs-lemkey2} happens
to $(\sigma, A_\sigma)$.
This is due to Lemma \ref{mhs-lemkey2},
applied to $A_\sigma\cap T\cap \omega^\ell$ (where  $A_\sigma\subseteq\omega^\ell$)
\footnote{Since $A_\sigma\cap T$ is $(\h p-q)$-big over $\sigma$,
$A_\sigma$ is $\h p$-big over $\sigma$
while $\cT\setminus T$ is $q$-small over $\sigma$}.
Therefore, 
we have $$
L_o\subseteq [\cT\setminus T]^\preceq.
$$
Therefore $L_o$ is $q$-small over $\sigma$
for all $\sigma\in T$
(since   $[\cT\setminus T]^\preceq$ is
\footnote{Since $\cT\setminus T$ is $q$-small over $\sigma$
(when $\sigma\in T$),
so its upward closure $[\cT\setminus T]^\preceq$
is also $q$-small over $\sigma$,
by   bushy tree combinatorial Lemma \ref{mhs-lembushyprune} item (1).}
).

\noindent \emph{Defining the core.}
 Let $\h T $ be 
 \begin{align}\label{mhs-eqdefT}
 \text{the set of $\sigma\in \h\cT\cap T$
 such that $L_d$ is $q$-small over
 every string in $[\eta,\sigma]$.
}
\end{align}

\begin{claim}\label{mhs-claimpropertyT}
We have 
\begin{enumerate}
\item $\h T$ is pruned;
\item $\h\cT\setminus\h T$ is $2q$-small over every $\sigma\in \h T$.
\end{enumerate}
\end{claim}
\begin{proof}

We firstly note that 
\begin{align}\label{mhs-eqsmallLd}
\text{$L_d$ is $q$-small over $\eta$.}
\end{align}
Let $L_{d,t}$ denote the set of strings 
that has been declared leaves of $\h\cT$
before moment $t$.
Since bigness (by its definition) must be witnessed by a finite set,
it suffices to show that 
$L_{d,t}$ is $q$-small over $\eta$
for all $t\in\omega$.
Suppose otherwise $L_{d,t}$ is $q$-big over $\eta$
witnessed by $q$-bushy tree $T_q$ rooted at $\eta$,
while $L_{d,t-1}$ is not.
Suppose it is $(\sigma, A_\sigma)$ and 
$\cT_\sigma$ that makes this change,
so by our construction of $\h S$,
$$L_{d,t}= L_{d,t-1}\cup (A_\sigma\setminus \ell(\cT_\sigma)).$$
Since $\ell(T_q)\subseteq L_{d,t}$
so
 $$\ell(T_q)\cap [\sigma]^\preceq\subseteq A_\sigma\setminus \ell(\cT_\sigma)
 \text{ and }
 \ell(T_q)\setminus [\sigma]^\preceq\subseteq L_{d,t-1}.$$
Since $A_\sigma\setminus \ell(\cT_\sigma) $ 
is $q$-small over $\sigma$
(recall from our construction)
and $T_q$ is $q$-bushy.
Therefore, 
$$\ell(T_q)\cap [\sigma]^\preceq = \emptyset.$$
Thus, $\ell(T_q)\subseteq L_{d,t-1}$,
a contradiction to $q$-small of $L_{d,t-1}$ over $\eta$.

For item (1):
Let $\sigma\in \h T$.
We firstly note that $\sigma$ cannot be a leaf of $\h\cT$.
Since $L_d$ is $q$-small over $\sigma$,
$\sigma\notin L_d$.
Since $L_o\subseteq \cT\setminus T$
while $\h T\subseteq T$, so $\sigma\notin L_o$.
So $\sigma$ is not a leaf of $\h\cT$.

Combine with   $\h p$-bushy of $\h\cT$,
$\sigma$ admits at least $\h p(|\sigma|)$
many immediate successors in $\h\cT$.
Among these immediate successors,
there are less than $q(|\sigma|)$ many of them
over which $L_d $ is $q$-big
(since $L_d$ is $q$-small over $\sigma$);
and less than $q(|\sigma|)$ many of them
belongs to $\cT\setminus T$ (since $\cT\setminus T$
is $q$-small over $\sigma$).
Therefore, more than $\h p(|\sigma|)-2q(|\sigma|)$
many   immediate successors of $\sigma$
belong to $\h T$. Thus, $\h T$ is pruned. 

For item (2):
Note that $\h\cT\setminus\h T$
consists of two parts:
\begin{itemize}
\item The set
$(\h\cT\setminus T)\setminus \h T$
($ \subseteq \h\cT\setminus T$)
which is $q$-small over every $\sigma\in T$
(therefore it is also $q$-small over every $\sigma\in \h T$
since $\h T\subseteq T$).

\item The set $(\h\cT\cap T)\setminus \h T$.
This set being $q$-small over every $\sigma\in\h T$
follows from bushy tree combinatorial Lemma \ref{mhs-lembushyprune}.

\end{itemize}
Thus by bushy tree combinatorial Lemma \ref{mhs-lembushymeasure},
we have $\h\cT\setminus\h T$
is $2q$-small over every $\sigma\in \h T$.
Thus we are done.

\end{proof}

Combine Claim \ref{mhs-claimforceR}, \ref{mhs-claimpropertyS}
and \ref{mhs-claimpropertyT},
we have $(\h\cT,\h T)$
is  a condition
(witnessed by $\eta, \h p, 2q$) extending $(\cT,T)$
that forces $\mcal R_\Psi$.
Thus we are done proving Lemma \ref{mhs-lemextkey}.

\subsection{Minimal Turing degree
and \ehd$_1$}
\label{mhs-secmineff}

Using \Cref{mhs-th0},
we show that there is a $z\in $\ehd$_1$
having minimal Turing degree
by considering a bushy trees through which
all paths have effective hausdorrf dimension 1.

\begin{corollary}
\label{mhs-coromindegehd1}
For every oracle $D$,
there exists a $z\in 2^\omega$
with  $\dim_{\mathrm{eH}}^D(z) = 1$
such that $z$ has minimal Turing degree.
\end{corollary}
\begin{proof}
For notation simplicity, we assume $D=\emptyset$
(the general case follows exactly the same way).
We construct a
computable non decreasing
function $h$
and a  tree $T\subseteq h^{<\omega}$
satisfying hypothesis of \Cref{mhs-th0}
such that   every infinite path through $T$
represents a real of effective hausdorrf dimension 1.

For a real $z\in 2^\omega$,
regard $z$ as a sequence 
$z_0z_1z_2\cdots$ of blocks
where
$z_n\in 2^{n^2}$.
Let $$h(n):= 2^{n^2}.$$
For each string $\sigma\in h^{<\omega}$,
regard $\sigma(0),\cdots,\sigma(n),\cdots$ as  blocks
in $z_0\in 2^{0^2},\cdots, z_n\in 2^{n^2}$ etc. 
So for a string $\sigma\in h^{<\omega}$,
it makes sense to write $K(\sigma)$
which is $K(z_0\cdots z_{|\sigma|-1})$.

\ \\

\noindent \emph{Defining $T$}.
Let $T$ be the set of $\sigma\in h^{<\omega}$
such that 
for every $\tau\preceq\sigma$,
$$K(\tau) \geq \big(\sum_{\ell<|\tau|}\ell^2\big) - |\tau|^2-O(1). $$
Let $$q(n):= c2^{n^2- 2n}$$
for some sufficiently large absolute constant $c $ (to be specified).

\ \\

\noindent\emph{Counting the number of immediate successors.}
Firstly, note that for every $\sigma\in T$,
\begin{align}\label{mhs-eq7}
&\text{there are  $<q(|\sigma|)$ many}\\ \nonumber
&\text{immediate successors of $\sigma$
in $h^{<\omega}\setminus T$.}
\end{align}
To see this,
suppose immediate successor 
$\tau^+$ of $\tau$ satisfies $$K(\tau^+)\leq \big(\sum_{\ell<|\tau^+|}\ell^2\big) -|\tau^+|^2-O(1)$$
So by Chain rules for $K$ (see e.g. Ming Li and Paul Vit\'anyi~\cite[Theorem~3.9.1]{LiVitanyi1997}) we have
\begin{align}\label{mhs-eq9}
K\bigg(\tau^+\big(|\tau|\big)\bigg|\tau, K(\tau)\bigg) & \leq  K(\tau^+|\tau, K(\tau))+O(1) \\ \nonumber
&\leq  K(\tau^+)-K(\tau)+O(1)\\ \nonumber
&\leq |\tau|^2 -2|\tau|+O(1).
\end{align}
Suppose $\tau^+(|\tau|) = z$, so $|z| = |\tau|^2$
and (\ref{mhs-eq9}) translates to:
\begin{align}\nonumber
K(z|\tau,K(\tau))\leq |z|-2\sqrt{|z|}+O(1).
\end{align}
Thus the number of such $z\in 2^{|\tau|^2}$
is bounded $O(2^{|\tau|^2-2|\tau|})<q(|\tau|)$.
The last inequality follows by our choice of constant $c$
(in the definition of $q$).
By (\ref{mhs-eq7}),
\begin{align}\label{mhs-eqprune}
\text{$T$ is pruned.}
\end{align}

\ \\

\noindent \emph{Smallness of $h^{<\omega}\setminus T$.}
Now
we show that 
\begin{align}\label{mhs-eq8}
\text{$h^{<\omega}\setminus T$
is $q$-small.}
\end{align}
To see this, suppose otherwise $h^{<\omega}\setminus T$
is $q$-big over some $\sigma\in T$.
Let $B_T\subseteq h^{<\omega}$
be the set of roots of $h^{<\omega}\setminus T$.
i.e., $\tau\in B_T$ iff $\tau\in h^{<\omega}\setminus T$
but all proper prefix of $\tau$ still belongs to $T$.
By bushy tree Combinatorial \Cref{mhs-lembushyprune} item (1)
(and the otherwise hypothesis),
$B_T$ is $q$-big over $\sigma$,
say witnessed by tree $S$.
Let $\tau\in \ell(S)$ be the longest leaf of $S$
(which must exist since $S$ is finite).
Clearly $\tau\succ\sigma$ since $\sigma\notin B_T$.
Let $\tau^- $ the immediate predecessor of $\tau$.
We have  $\tau^-\in T$
(by root of $B_T$ for $h^{<\omega}\setminus T$)
and all immediate successors of $\tau^-$ belong to $B_T$.
But $S$ is $q$-bushy so $\tau^-$ admits 
$\geq q(|\tau^-|)$ many immediate successors.
This contradicts with (\ref{mhs-eq7})
so (\ref{mhs-eq8}) is justified.

\ \\

Obviously,
$h,q$ satisfies
hypothesis of \Cref{mhs-th0}
since $$h(n)/(q(n)\cdot N_h(n)^k)= 2^{2n}/(c\cdot O(n^3)^k)\rightarrow\infty.$$
By (\ref{mhs-eqprune}) and (\ref{mhs-eq8}) $T$
also satisfies hypothesis of \Cref{mhs-th0}.
So there is a $G\in [T]$ such that $G$ has minimal
Turing degree. Let $z\in 2^\omega$ be the real 
$G$ represents. It remains to check $z$ has effective hausdorrf dimension 1.

\ \\
\noindent\emph{Effective hausdorrf dimension of $z$.}
By definition of $T$, for every $n\in\omega$,
$$K\bigg(z \uhr \sum_{\ell <n} \ell^2\bigg)\geq \sum_{\ell <n} \ell^2 - n^2-O(1).$$
The $K$-complexity of $z$ at a general position will be controlled by 
its $K$-complexity at these special length.
Let $m\in\omega$ and 
suppose $n\in\omega$ so that 
$$\sum_{\ell<n}\ell^2\leq m<\sum_{\ell<n+1}\ell^2.$$
We have
\begin{align}\nonumber
 \frac{K(z\uhr m)}{m} \geq&  \frac{K\big(z\uhr \sum_{\ell<n}\ell^2\big)-O(1) }{m}
\\ \nonumber
 \geq& \frac{\sum_{\ell <n} \ell^2 - n^2-O(1)}{n^2+ \sum_{\ell <n} \ell^2}
\\ \nonumber
 =&1-o_{n\rightarrow\infty}(1).
\end{align}
Thus we are done.

\end{proof}

\def\bushy{bushy$_{\msf{DNR}}$}
\def\bigdnr{big$_{\msf{DNR}}$}
\def\smalldnr{small$_{\msf{DNR}}$}

\section{Forcing a minimal degree on a generalized bushy tree}
\label{mhs-secminibushy22}

In this section we generalize
the bushy tree combinatorics
and employ the identical framework
of \Cref{mhs-th0}
to show that $\msf{DNR}_{\epsilon n}$
does not \encode\ \nonmin.

\begin{theorem}
\label{mhs-th022}
For any $\epsilon >0$,
every  $x\in\omega^\omega$, there exists
a $\msf{DNR}_{\epsilon n}$-solution $G$ to $x$ such that 
$G$ has minimal Turing degree. 
i.e., $\msf{DNR}_{\epsilon n}$ does not 
\encode\ \nonmin.
\end{theorem}

\textbf{Organization of section \ref{mhs-secminibushy22}.}
We firstly look at what difficulties do we have
when applying the proof of \Cref{mhs-th0}
(section \ref{mhs-subsecdifficulty}).
Then we point out that this difficulty 
can be overcome by generalizing the notion of bushiness
(section \ref{mhs-subsecgeneralbushy}).
In section \ref{mhs-subsecgeneralcomb}
we generalize the bushy tree combinatorics 
to that of generalized bushy tree.
In section \ref{mhs-subsecgeneralproof}
we demonstrate that the proof of \Cref{mhs-th0}
can be directly copied here, with bushiness 
replaced by generalized bushiness,
to be a proof of \Cref{mhs-th022}.

\subsection{What do we need to improve.}
\label{mhs-subsecdifficulty}
Throughout Section \ref{mhs-secminibushy22}
and  \ref{dnrencode-sectionehd},
for a partial string $\sigma\in\omega^{\subseteq\omega}$,
we use the notation $\msf{DNR}^\sigma_h$
to denote the set of partial string $\tau$
(with no restriction on its domain)
dominated by $h$ (on their common domain)
such that 
for every $n\in dom(\sigma)\cap dom(\tau)$,
$\tau(n)\ne \sigma(n)$.

Let $g(n): = \epsilon n$.
For a $x\in\omega^\omega$,
we would like to put 
 $\msf{DNR}^x_g$ 
as a tree $T$ satisfying hypothesis of \Cref{mhs-th0}.
To this end,
consider $0=N_0<N_1<\cdots\in\omega$
where $N_{\ell+1}$ is sufficiently large 
depending on $N_\ell$.
For each $\ell\in\omega$,
fix a computable (uniformly in $\ell$) bijection 
$$\phi_\ell: g^{[N_\ell,N_{\ell+1})}\rightarrow |g^{[N_\ell,N_{\ell+1})}|\subseteq \omega.$$
For each $\ell\in\omega$, $(\phi_\ell:\ell\in\omega)$ naturally
give rise to a bijection
from $g^{[0,N_\ell)}$ to $$|g^{[N_0,N_1)}|\times\cdots\times |g^{[N_{\ell-1},N_\ell)}|\subseteq\omega^\ell.$$
 When there is no ambiguity, denote all 
 these bijection by $\phi$.
 
 Consider the $\phi$-image of 
$g^{<\omega} $ and 
 $\msf{DNR}^x_g$
Clearly $\phi(g^{<\omega})$
is a tree of form $h^{<\omega}$
where 
\begin{align}\label{mhs-eqdefhT}
\text{
$h(\ell) = |g^{[N_\ell,N_{\ell+1})}|$;
we let $T^*:= \phi( \msf{DNR}^x_g)$}
\end{align}
is a pruned homogeneous tree.
Since $N_{\ell+1}$ is sufficiently large depending on $N_\ell$,
so $h(\ell+1)$ is sufficiently larger than $h(0),\cdots,h(\ell)$,
so good news is:
$$N_h(\ell) = 2+\sum_{\h\ell<\ell} \log_2(h(\h\ell)) = (1+o_{\ell\rightarrow\infty}(1))\log_2 (h(\ell-1)).$$
Unfortunately, 
this is not enough to verify hypothesis of \Cref{mhs-th0}
since $h^{<\omega}\setminus T^*$ is not small enough.
Note that for any $\ell\in\omega$ and $\sigma\in T^*\cap\omega^\ell$,
$\sigma$ admits approximately 
$$
h(\ell)\cdot \prod_{n\in [N_\ell,N_{\ell+1})}(1-1/(\epsilon n))=
o_{\ell\rightarrow\infty}(1) h(\ell).
$$
many immediate successors   in $T^*$.
Thus, for any function $q:\omega\rightarrow\mathbb R$
so that $h^{<\omega}\setminus T^*$ is $q$-\smalldnr,
we have $h(\ell)/q(\ell)\rightarrow 1$,
failing the hypothesis of \Cref{mhs-th0}.

\ \\

\subsection{How to overcome: a generalized bushiness notion.}
\label{mhs-subsecgeneralbushy}

When it comes to guarantee a $\msf{DNR}$ solution,
\begin{align}\nonumber
&\text{it is not the number
of immediate successors
that we 
}\\ \nonumber
&\text{want to be small; but the set of immediate successors
}\\ \nonumber
&\text{being hard for $\msf{DNR}$ instance
to eliminate.}
\end{align}
We explain what do we mean by ``hard for $\msf{DNR}$ instance
to eliminate".
\def\submeasure{sub-measure}

\begin{definition}[$\msf{DNR}$ \submeasure]
For $n\in\omega$ and a set $A\subseteq \omega^n$,
let 
$ \t\nu_n(A)$ 
denote 
the smallest number $q\in\omega$
such that 
there are $q$ many 
strings $\sigma_0,\cdots,\sigma_{q-1}\in \omega^n$
such that $$A\cap (\cap_{\h q<q}\msf{DNR}^{\sigma_{\h q}})=\emptyset.$$
We omit the subindex $n$ when there is no ambiguity.

\end{definition}

The key point is
\begin{remark}[Key observation]
 Although the set  
$  g^{[N_\ell,N_{\ell+1})}\setminus  \msf{DNR}^x_g  $ 
consists of a large proportion  of $g^{[N_\ell,N_{\ell+1})}$,
its $\t\nu$-\submeasure\ is small as:
\begin{claim}\label{mhs-claim2}
We have 
$$
\t\nu\big(\msf{DNR}^x_g\cap \omega^{[N_\ell,N_{\ell+1})}\big)\geq (\epsilon N_\ell-2) \text{ and }
\t\nu\big(g^{[N_\ell,N_{\ell+1})}\setminus  \msf{DNR}^x_g \big) \leq  1.
$$
\end{claim}
\begin{proof}
For the first inequality,
if $p\in\omega$ and $\sigma_0,\cdots,\sigma_{p-1}$
witnesses 
$$
\t\nu\big(\msf{DNR}^x_g\cap \omega^{[N_\ell,N_{\ell+1})}\big)=p,
$$
then there must be a coordinate $n\in [N_\ell,N_{\ell+1})$
such that $$\{\sigma(n):n<p\}\cup\{x(n)\}\supseteq g(n).$$
So $p\geq [g(n)]-1\geq \epsilon N_\ell-2$.

The equality 
$$\t\nu\big(g^{[N_\ell,N_{\ell+1})}\setminus  \msf{DNR}^x_g \big) = 1$$
 is witnessed by $x\uhr [N_\ell,N_{\ell+1})$.

 \end{proof}
\end{remark}


Through the bijection $\phi$,
each $\t\nu_{N_{\ell+1}-N_\ell}$ naturally give rise to a
\submeasure\ (denoted as $\nu_\ell$) on $\omega$, namely 
$$\nu_\ell:=  \t\nu_{N_{\ell+1}-N_{\ell}}(\phi_\ell^{-1}(A)).$$
Upon obtaining the \submeasure\ $\nu_\ell$,
we may generalize the notion of bushyness
\begin{definition}[$p$-\bushy]
\label{mhs-defgenerabushy}
For $p\in\omega^\omega$,
a tree $S\subseteq \omega^{<\omega}$
is \emph{$p$-\bushy}  (over its root)
iff
for every non leaf $\sigma\in S$,
the $\nu_{|\sigma|}$-\submeasure\ of $$
\{a\in\omega: \sigma\cdot a\in S\}
$$
is at least $p(|\sigma|)$.
The notion of $p$-\bigdnr\  over $\sigma$, $p$-\smalldnr\ over $\sigma$
can be generalized similarly;
and are denoted as $p$-\bigdnr\ and $p$-\smalldnr.
\end{definition}

Now \Cref{mhs-claim2} directly translates to:
\begin{claim}
[\Cref{mhs-claim2} rephrased]
\label{mhs-claim3}
Let function $p: \omega\ni \ell\mapsto \epsilon N_\ell-2\in \mathbb R$.
We have $T^*$ is pruned, $h^{<\omega}$ is $p$-\bushy\ and $h^{<\omega}\setminus T^*$
is $2$-\smalldnr\ over every $\sigma\in  T^*$.

\end{claim}
\begin{proof}
The $p$-\bushy\ and $2$-\smalldnr\
of $h^{<\omega}, h^{<\omega}\setminus T^*$ 
respectively follows directly from \Cref{mhs-claim2}.
The prune of $T^*$ is trivial.

\end{proof}


Unfortunately,
for the function $p$ and constant function $q\equiv 2$ and tree $h^{<\omega}$,
 we do not yet have $p/(qN_h^k)\rightarrow\infty$
 (recall the definition of $N_h$
(\ref{mhs-eqdefN}))
\footnote{This means, roughly speaking, the tree $h^{<\omega}$
is yet to large so it makes $\Psi^G$ very hard to recover the information of $G$
when $G$ ranging over $h^{<\omega}$.
The requirement 
$p/(qN_h^k)\rightarrow\infty$,
as commented in \Cref{mhs-remark0},
due to split number in \Cref{mhs-lemkey}
$>\log_2|T\cap\omega^\ell|$.
This number does concern 
the cardinality of $T\cap \omega^\ell$.
}.
To overcome this,
\begin{align}\nonumber
&\text{We thin the tree $h^{<\omega}$,
sacrificing  a little \bushy ness}\\ \nonumber
&\text{in trade of saving a vast amount 
of cardinality (see \Cref{mhs-lemthin}).}
\end{align}

\noindent\textbf{Thinning $h^{<\omega}$
to match the hypothesis of \Cref{mhs-th0}.}

\begin{lemma}
\label{mhs-lemthin}
Let $3\epsilon< M<N\in\omega$.
There is a set $B\subseteq g^{[M,N)}$
such that 
\begin{align}\nonumber
\text{$\t\nu_{N-M}(B)\geq \epsilon M/3$
and $\log_2 |B|\leq O( M\log_2 N)$.
}
\end{align}
\end{lemma}
\begin{proof}
To form $B$,   simply select 
$$ \left(\frac{N}{M}\right)^{2M} \cdot 3\epsilon N^2\leq N^{2M+3}$$
many elements  uniformly randomly
(and independently of each other) in $g^{[M,N)}$.

For a set $A\subseteq g^{[M,N)}$,
 in proof of \Cref{mhs-lemthin},
 we say $A$ is a product set   iff
$A = A_M\times\cdots\times A_{N-1}$ where $\emptyset\ne A_\ell\subseteq \omega$;
in which case we write $A(\ell)$ for $A_\ell$.
Note that for every $\t q\geq 2$,
 $\t\nu_{N-M}(B)\geq \t q$ if and only if
\begin{align}\label{mhs-eq45}
&\text{for all product subset $A$ of $g^{[M,N)}$
with $|A(\ell)|<\t q$}\\ \nonumber
&\text{for all $\ell\in [M,N)$,
$B\cap \msf{DNR}^A\ne\emptyset$.}
\end{align}
Let $\mcal P$ denote the collection of all product subset of $g^{[M,N)}$.
Clearly 
\begin{align}\nonumber
\log|  \mcal P|\leq  \sum_{\ell\in [M,N)}\log(2^{\epsilon\ell})
\leq \epsilon N^2 .
\end{align}

Note that 
for a product subset $A$ of $g^{[M,N)}$
with
$|A(\ell)|\leq \epsilon M/3$ for all $\ell\in[M,N)$, 
let $\sigma\in g^{[M,N)}$ be uniformly random, then 
\begin{align}\nonumber
\mathbb P(\sigma\in \msf{DNR}^A)\geq \prod_{\ell\in [M,N)}
(1-\frac{\epsilon M}{2\epsilon \ell})&\geq\prod_{\ell\in [M,N)}
\exp\big\{ -\frac{M}{\ell}\big\} \\ \nonumber
= & \exp\big\{-M\sum_{\ell\in [M,N)}1/\ell\big\}\\ \nonumber
\geq& \exp\big\{-2M(\log N-\log M)\big\}
 = \left(\frac{M}{N}\right)^{2M}.
\end{align}

 Now by Borel-Cantelli lemma,
 \begin{align}\nonumber
 &\mathbb P\bigg(\exists A\in \mcal P 
 \text{ with }|A(\ell)|\leq \epsilon M/3
 \text{ for all $\ell\in [M,N)$ s.t. }B\cap \msf{DNR}^A=\emptyset\bigg)\\ \nonumber
 \leq& |\mcal P|\cdot \mathbb P(\sigma\notin \msf{DNR}^A)^{|B|}\\ \nonumber
 \leq& \exp\{ \epsilon N^2\}\cdot
 \left(1-\left(\frac{M}{N}\right)^M\right)^{|B|}\\ \nonumber
 \leq &\exp\{\epsilon N^2\}\cdot \left(1-\left(\frac{M}{N}\right)^{2M}\right)^{1/\left(\frac{M}{N}\right)^{2M} \cdot 3\epsilon N^2}\\ \nonumber
 \leq& \exp\{\epsilon N^2\}\cdot \exp\{-3\epsilon N^2\}<1.
 \end{align}
That is, by (\ref{mhs-eq45}), $\mathbb P(\t\nu_{N-M}(B)<\epsilon M/3)<1$.
Thus we are done.

\end{proof}

Now using \Cref{mhs-lemthin},
for each section $[N_\ell,N_{\ell+1})$,
select (uniformly computably in $\ell$) a set $B_\ell\subseteq  g^{[N_\ell,N_{\ell+1})}$
so that 
\begin{align}\nonumber
&\text{$\t\nu_{N_{\ell+1}-N_\ell}(B_\ell)\geq \epsilon N_\ell/3$
and}\\ \nonumber
&\text{$\log_2 |B_\ell|\leq O_\epsilon \bigg(  N_\ell\log_2 N_{\ell+1} \bigg)$.
}
\end{align}
Define tree $\cT^*$ to be the set of $\sigma\in \omega^{<\omega}$
such that 
$$
\sigma(\ell)\in \phi(B_\ell)\text{ for all }\ell<|\sigma|.
$$
Clearly $\cT^*$ is a pruned homogeneous tree
such that 
\begin{align}\label{mhs-eqbushyS}
\text{ $\cT^*$ is $p^*$-\bushy\ where 
$p^*(\ell) = \epsilon N_\ell/3$.}
\end{align}
 Let $N_{\cT^*}(\ell):= 2+\log_2 |\cT^*\cap \omega^\ell|$,
we have 
\begin{align}\nonumber
N_{\cT^*}(\ell)=2+\sum_{\h\ell<\ell}\log_2|B_{\h\ell}|
& \leq \sum_{\h\ell<\ell} O_\epsilon \bigg( N_{\h\ell}\log_2 N_{\h\ell+1}\bigg)
\\ \nonumber
&\leq O_\epsilon(N_{\ell-1}\log_2 N_\ell).
\end{align}
The last inequality follows by $N_{\ell }$ sufficiently large depending on $N_{\ell-1}$.
 Therefore
 \begin{align}
\label{mhs-eqhyppq222}
\lim_{\ell\rightarrow\infty}\frac{p^*(\ell)}{q(\ell)(N_{\cT^*}(\ell))^k}
 =\frac{\epsilon N_\ell}{2\cdot O_\epsilon(N_{\ell-1}\log_2 N_\ell)^k}\rightarrow\infty
 \end{align}
Again,
the $\rightarrow\infty$ conclusion 
 follows by $N_{\ell }$ sufficiently large depending on $N_{\ell-1}$.
 We obviously have
 \begin{claim}\label{mhs-claimpruneT}
 We have $\cT^*\setminus T^*$
 is $2$-\smalldnr\ over every $\sigma\in T^*$ and $\cT^*\cap T^*$ is pruned.
 \end{claim}
 \begin{proof}
 The \smalldnr ness follows directly from \Cref{mhs-claim3}
 since $\cT^*\subseteq h^{<\omega}$.
 
 Since both trees are homogeneous,
 their intersection is also homogeneous.
 And both $[\cT^*], [T^*]$ can be written 
 as an infinite product,
 denoted as
 $\prod_\ell \cT^*(\ell)$, $\prod_\ell T^*(\ell)$
 (where $\cT^*(\ell),T^*(\ell)\subseteq\omega$).
 It suffices to show that $\cT^*(\ell)\cap T^*(\ell)\ne\emptyset $
 for all $\ell\in\omega$.
 
 So $p^*$-\bushy\ of $\cT^*$ and 
 and $2$-\smalldnr\ $\cT^*\setminus T^*$ 
 over every $\sigma\in T^*$   
 translates to 
 \begin{align}\nonumber
 \nu_\ell(\cT^*(\ell))\geq p^*(\ell)\text{ and }
 \nu_\ell(\cT^*(\ell)\setminus T^*(\ell))<2.
 \end{align}
 Thus
 $$
 \cT^*(\ell)\cap T^*(\ell)\ne\emptyset.
 $$
Thus we are done.
 \end{proof}

In summary, (\ref{mhs-eqbushyS})(\ref{mhs-eqhyppq222})
and \Cref{mhs-claimpruneT}
together shows that let $q^*:= $ constant $2$
\footnote{We obviously have $T^* \subseteq \msf{DNR}^x_{\epsilon n}$
so it suffices to .}, 
\begin{align}\label{mhs-eqfirstcondition}
&\text{Trees }\cT^*,\cT^*\cap T^*\text{ and }p^*,
q^*\text{ satisfies the hypothesis of 
}\Cref{mhs-th0}\\ \nonumber
&\text{ with bushy (small) 
replaced by \bushy\ (\smalldnr)}.
\end{align}
 Now,
once we 
generalize the bushy tree combinatorics 
to generalized bushiness notion \Cref{mhs-defgenerabushy},
then
\begin{align}\nonumber
&\text{The proof of \Cref{mhs-th0}
can be literally copied here }\\ \nonumber
&\text{to be a proof of \Cref{mhs-th022} 
without changing one word.
}
\end{align}

\subsection{\bushy\ tree combinatorics}
\label{mhs-subsecgeneralcomb}

The bushy tree combinatorics actually generalize directly,
we still write down the proofs to make it convenient to check them.
We firstly note that $\nu_\ell$ are sub additive.
  \begin{claim}
 [Sub additive  of $\nu_\ell$]
 \label{mhs-claimsubadd}
 For any $A_0,A_1\subseteq\omega$,
  $\nu_\ell(A_0\cup A_1)\leq \nu_\ell(A_0)+\nu_\ell(A_1)$.
 \end{claim}
 \begin{proof}
 Suppose $\sigma_{i,0},\cdots,\sigma_{i,q_i-1}$ witness
 $\t\nu_{N_{\ell+1}-N_\ell}(\phi^{-1}(A_i)) = q_i$.
 Clearly, $(\sigma_{i,\h q}: i<2, \h q<q_i)$ witness
 $\t\nu_{N_{\ell+1}-N_\ell}(A_0\cup A_1)\leq q_0+q_1$
 these $\sigma_{i,\h q}$  eliminate
 all strings in $A_0\cup A_1$.

 \end{proof}

  \begin{lemma}[Measure behaviour]
 \label{mhs-lembushymeasure22}
  Let $B,A\subseteq \omega^{<\omega}$.
  \begin{enumerate}
  \item 
  If $B $ is $p$-\bigdnr\ over $\eta$ and $A$ is $q$-\smalldnr\  over $\eta$, then
  $B\setminus A$ is $(p-q)$-\bigdnr\ over $\eta$.
 \item 
 If  $A_i$ is $q_i$-\smalldnr\  over $\eta$ (for each $i<2$), then $A_0\cup A_1$ is $(q_0+q_1)$-\smalldnr\  over $\eta$.
 \end{enumerate}
   \end{lemma}
   \begin{proof}
   We prove item (1) and item (2) follows directly from item (1).
For convenience suppose $\eta = \bot$.
   Suppose $p$-\bushy\ tree $T$  witnesses $p$-\bigdnr\ of $B$.
   We prove by induction on height of $T$ (which is $\max_{\tau\in\ell(T)}|\tau|$).
 If height of $T = 1$, then the conclusion follows from \submeasure\ of $\nu_0$
 (\Cref{mhs-claimsubadd}).
 Suppose the conclusion holds for height of $T\leq \ell -1$ and now 
 height of $T = \ell$.
 Consider the set $A_1$ of 1-length string $a\in\omega$
 such that over $a$, $A$ is $q$-\bigdnr.
 By \Cref{mhs-lembushyconcatenation22},
 $A_1$ is $q$-\smalldnr\
 (i.e., $\nu_0(A_1)< q(0)$).
 Combine with $p$-\bushy\ of $T$
 (and sub additive of $\nu_0$ \Cref{mhs-claimsubadd}),
 $$\nu_0\big((T\cap \omega^1)\setminus A_1\big)\geq p(0)-q(0)$$ 
 
 On the other hand, 
 for every $b\in B_1:=(T\cap \omega^1)\setminus A_1$,
since $A$ is $q$-\smalldnr\
over $b$ while $\ell(T)$ is $p$-\bigdnr\ over $b$,
by induction hypothesis,
there is a $(p-q)$-\bushy\ tree $T_b$ rooted at $b$
witnessing $(p-q)$-\bigdnr\ of $\ell(T)\setminus A$ over $b$.
But $$\{\bot\}\cup\big( \cup_{b\in B_1}T_b\big)$$ 
is a $(p-q)$-\bushy\ tree witnessing $(p-q)$-\bigdnr\ of $B\setminus A$ over $\bot$.

   \end{proof}
      
      \begin{lemma}[Concatenation]
  \label{mhs-lembushyconcatenation22}
  This is the same as the proof for usual bushy tree.
Suppose $B$ is $p$-\bigdnr\ over $\eta$
  and for each $\sigma\in B$, let
  set $B_\sigma$ be $p$-\bigdnr\ over $\sigma$ for all $\sigma\in B$.
  Then $\cup_{\sigma\in B}B_\sigma$ is $p$-\bigdnr\ over $\eta$.
 \end{lemma}
    \begin{proof}
   Suppose $p$-\bushy\ tree $T$ witnesses $p$-\bigdnr\ of $B$
   and for each $\sigma\in \ell(T)$,
   tree $T_\sigma$ witnesses $p$-\bigdnr\ of $B_\sigma$
   over $\sigma$.
   Note that $T\cup(\cup_{\sigma\in\ell(T)}T_\sigma)$
   is $p$-\bushy.
 Thus this tree witnesses the $p$-\bigdnr\ of $B\cup(\cup_{\sigma\in B}B_\sigma)$.

   \end{proof}
It will be convenient to have the following.
\begin{lemma}
[Pruning]
\label{mhs-lembushyprune22}
We have
\begin{enumerate}
\item Set $[B]^\preceq$ is $p$-\bigdnr\  over $\eta$ if and only if 
$B$ is.
 
\item Suppose $A$ is $q$-\smalldnr\  over $\eta$
and $T $ is $p$-\bushy.
Let $\h T$ be the set of $\sigma\in T$
such that $A$ is $q$-\smalldnr\  over every 
string in $[\eta,\sigma]$.
Then $T\setminus \h T$ is $q$-\smalldnr\  over 
every $\sigma\in \h T$.  
\end{enumerate}
\end{lemma}
\begin{proof}
This is exactly the same as that of \Cref{mhs-lembushyprune}.
Yet we write down the proof to make it easier to check it.

For item (1).
Suppose finite $p$-\bushy\ over $\eta$ tree $T_B$  witnesses the $p$-\bigdnr\  of $[B]^\preceq$
over $\eta$.
Consider the set $\t T\subseteq T_B$
by delete those node $\sigma$ so that some proper prefix of $\sigma$
already lies in $[B]^\preceq$.
Clearly $\t T$ is a tree rooted at $\eta$
and $\ell(\t T)\subseteq B$.
The point is $\t T$ is $p$-\bushy.
To see this, note that for every $\sigma\in \t T$:
\begin{itemize}
\item
either   $\sigma\in B$ 
so all its immediate  successors are deleted;
\item or $\sigma\notin B$ and no immediate successor of $\sigma$ 
is deleted.
\end{itemize}
Thus $\t T$ is a $p$-\bushy\ over $\eta$ tree witnessing the $p$-\bigdnr\  of $B$ over $\eta$.

For item (2).
Suppose other wise $T\setminus \h T$ 
is $q$-\bigdnr\  over some $\sigma\in \h T$.
Since trees are downward closed (up to its root),
there is a prefix free set $\h B\subseteq T$
so that $T\setminus \h T = [B]^\preceq$
(so every proper prefix of strings in $B$ is still in $\h T$).
By item (1) and the otherwise hypothesis,
 $B$ is $q$-\bigdnr\  over $\sigma$.
 By definition of $\h T$,
 for every $\tau\in B$,
 $A$ is $q$-\bigdnr\  over either $ \tau$ or some of its proper prefix.
 But proper prefix of $B$ is still in $\h T$,
 so (by definition $\h T$)
it must be the case $A$ is $q$-\bigdnr\  over $ \tau$.
Now we have shown that $A$ is $q$-\bigdnr\  over every $\tau\in B$,
combine with $q$-\bigdnr\  of $B$ over $\sigma$
(by bushy tree combinatorial Lemma \ref{mhs-lembushyconcatenation22}),
we have $A$ is $q$-\bigdnr\  over $\sigma $, a contradiction to 
$\sigma\in \h T$.

\end{proof}

\subsection{Proof of \Cref{mhs-th022}}
\label{mhs-subsecgeneralproof}

As we mentioned, the proof of \Cref{mhs-th0} can now 
be copied (with bushy replaced by \bushy)
to be a proof of \Cref{mhs-th022}.
Yet we write down some of the proof to make it easier 
to check the proof.
We firstly define  forcing condition for \Cref{mhs-th022}
which is an analog of \Cref{mhs-defconditionth0}.
\begin{definition}[condition]
\label{mhs-defconditionth022}
A \emph{condition} $d$ in Section \ref{mhs-secminibushy22}
is a tuple $(  \cT, T)$
where for some string $\eta\in\omega^{<\omega}$, $\cT, T$ are
infinite trees rooted at $\eta$
such that 
\begin{enumerate}
\item $\cT\subseteq \cT^*$ is \strongcomp;
and $T\subseteq \cT$ is pruned;
\item For some computable function $p,q:\omega\rightarrow\mathbb R^{>0}$
with 
\begin{align}\label{mhs-eqhyppq022}
 \dfrac{p(n)}{q(n)N_{\cT^*}(n)^k}\rightarrow \infty\text{ for all }k\in\omega,
\end{align}
we have $\cT $ is $p$-\bushy; and $\cT\setminus T$
is $q$-\smalldnr\ over each $\sigma\in T$.
\end{enumerate}
\end{definition}

In (\ref{mhs-eqfirstcondition}), we
have verified that $(\cT^*, \cT^*\cap T^*)$ is indeed a condition
(witnessed by empty string, $p^*$ and $q^*$).
 Again, it suffices to prove the extension lemma.
\begin{lemma}
[Extension]
\label{mhs-lemextkey22}
Let condition $( \cT, T)$
witnessed by $\eta ,p ,q $; let
Turing function $\Psi$.
There is an 
extension of $(\cT, T)$
that satisfies $\mcal R_\Psi$.
\end{lemma}

\noindent
\textbf{Proof of \Cref{mhs-lemextkey22}.}

All proofs are identical to that of \Cref{mhs-lemextkey}.
We write down some of these proofs to make it easier to check.
\begin{lemma}[$N$-split for one]
\label{mhs-lemkey22}
Suppose there is no extension of 
$(\cT,T)$ satisfying
the ``non total or  computable" clause of
 $\mcal R_\Psi$.
For every $\ell>|\eta|$,  let $$N:=2+\log_2|T\cap\omega^\ell|,$$
we have: for every $\sigma\in T\cap \omega^\ell$,
there are infinitely many $n\in\omega$
such that  $\Ld^\sigma_{n,4\h p}$
contains at least $N $ many nonempty 
mutually disjoint members.

\end{lemma}
\begin{proof}
Suppose otherwise
(witnessed by $\ell$ and $\sigma\in T\cap \omega^\ell$),
for some $\t n\in\omega$:
 \begin{align}
 \label{mhs-otherwisehyplemkey22}
& \text{$\Ld^\sigma_{n,4\h p}$
does not admit  $N $ many }\\ \nonumber
&\text{nonempty 
mutually disjoint members for all $n\geq \t n$.}
\end{align}
For each $n\geq \t n$, consider the set $W^\sigma_{n,4\h p}$
of $\rho\in 2^n$ so that
\begin{align}\nonumber
\text{the set $\Psid(\rho)\cap S$
is $4\h p$-\bigdnr\  over $\sigma$.}
\end{align}
 i.e.,
$\{\rho\}$ is a member of $\Ld_{n,4\h p}^\sigma$.
Clearly, by the otherwise hypothesis,
\begin{align}\label{mhs-eqboundW22}
|W^\sigma_{n,4\h p}|< N\text{ for all but finitely many }n\in\omega.
\end{align}
It is easy to see that 
\begin{claim}\label{mhs-claim022}
We have
\begin{enumerate}
\item The set
$W^\sigma_{n,4\h p}$ is c.e. uniformly in $n$;
\item The set $\bigcup_{n\geq \t n} W^\sigma_{n,4\h p}$
is downward closed. i.e., For each $n\in\omega$,
$$ W^\sigma_{n+1,4\h p}\subseteq [W^\sigma_{n,4\h p}]^\preceq.$$

\end{enumerate}
\end{claim}
\begin{proof}
Item (1) is trivial since whether a finite set of strings is $\h p$-\bigdnr\  over $\sigma$ is decidable.
Item (2) is trivial since the same set witnessing $\rho\in W^\sigma_{n+1,4\h p}$ also witnesses
$\rho\uhr n \in W^\sigma_{n ,4\h p}$.
\end{proof}
 
\begin{claim}[Key observation]
\label{mhs-claimkey22}
For all but finitely many $n\in\omega$,
 the set $$\Psid(2^n\setminus W^\sigma_{n,4\h p})\cap \cT$$
is $8N\h p$-\smalldnr\ over $\sigma$.
\end{claim}
\begin{proof}
Let $n\geq \t n$ (recall the otherwise hypothesis (\ref{mhs-otherwisehyplemkey22}) of  \Cref{mhs-lemkey22}).
Suppose
\begin{align}
\text{ $\Psid(2^n\setminus W^\sigma_{n,4\h p})\cap \cT$ is $4\h p$-\bigdnr\  over $\sigma$
}
\end{align}
otherwise we are done.
 Let $V_0\subseteq 2^n\setminus W^\sigma_{n,4\h p}$
 be the smallest (in the sense of subset) nonempty set so that 
 $\Psid(  V_0)\cap \cT$ is $4\h p$-\bigdnr\  over $\sigma$.
 The key observation here is that 
 \begin{align}\label{mhs-eqkeyobs022}
\text{ $\Psid(V_0)\cap \cT$ is $8\h p$-\smalldnr\ over $\sigma$.}
 \end{align}
 Because take an arbitrary $\rho\in V_0$,
 \begin{itemize}
 \item 
 since $\rho\notin W^\sigma_{n,4\h p}$,
 $\Psid(\rho)\cap \cT$ is $4\h p$-\smalldnr\ over $\sigma$;
 \item by smallest of $V_0$, $\Psid(V_0\setminus \{\rho\})\cap \cT$
 is $4\h p$-\smalldnr\ over $\sigma$.
 \end{itemize}
 Therefore, by bushy tree combinatorial \Cref{mhs-lembushymeasure22},
 (\ref{mhs-eqkeyobs022}) follows.
 Now similarly as how we choose $V_0$,
 let $V_1\subseteq 2^n\setminus (V_0\cup W^\sigma_{n,4\h p})$
 be the smallest nonempty set so that 
 $\Psid(  V_1)\cap \cT$ is $4\h p$-\bigdnr\  over $\sigma$.
 Similarly as  (\ref{mhs-eqkeyobs022}),
 we have $\Psid(V_1)\cap \cT$ is $8\h p$-\smalldnr\ over $\sigma$.
 Keep doing this, in the end, we obtain
 a partition $V_0,\cdots, V_{N_0}$ of $2^n\setminus W^\sigma_{n,4\h p}$
 such that 
 \begin{align}\label{mhs-eq022}
&\text{ $\Psid(V_m)\cap \cT$
 is $8\h p$-\smalldnr\ over $\sigma$ for all $m\leq N_0$;}
 \\ \label{mhs-eq122}
 &\text{$\Psid(V_m)\cap \cT$
 is $4\h p$-\bigdnr\  over $\sigma$ for all $m< N_0$. }
 \end{align}
 By the otherwise hypothesis
 (of \Cref{mhs-lemkey22}) and (\ref{mhs-eq122}), we have $N_0<N$.
Therefore, combine (\ref{mhs-eq022}) with  bushy tree combinatorial  \Cref{mhs-lembushymeasure22},
 we have 
 \begin{align}\nonumber
\text{$\Psid(2^n\setminus W^\sigma_{n,4\h p})\cap \cT$
is $8N\h p$-\smalldnr\ over $\sigma$.}
\end{align}
Thus we are done.
\end{proof}
 
\begin{claim}[\Cref{mhs-claimkey22} slightly improved]
\label{mhs-claimkey222}
The following
set is $(8N\h p+q)$-\smalldnr\ over $\sigma$,
$$\bigg(\bigcup_{n\geq \t n}\Psid(2^n\setminus W^\sigma_{n,4\h p})\bigg)\cap \cT. $$

\end{claim}
\begin{proof}
Suppose otherwise
the set is $(8N\h p+q)$-\bigdnr\  over $\sigma$, say containing
the $(8N\h p+q)$-\bigdnr\  (over $\sigma$) prefix free finite set $B\subseteq \cT$.
Let $\h n\in\omega$ be sufficiently large
so that for every $X\in [B]$
\footnote{For each $\tau\in B$,
let $n_\tau$ so that $(\Psi^\tau\uhr n_\tau)\downarrow\notin W^\sigma_{n_\tau,4\h p}$
and let $\h n$ be larger than all $(n_\tau:\tau\in B)$.
},
\begin{align}\label{mhs-eq422}
(\Psi^X\uhr \h n)\downarrow\rightarrow \Psi^X\uhr \h n\notin W^\sigma_{\h n,4\h p}.
\end{align}
By bushy tree combinatorial \Cref{mhs-lembushymeasure22},
$B\cap T$ is $8N\h p$-\bigdnr\  over $\sigma$.
Now for each $\tau\in B$, consider
the set  of 
$\h\tau\in \cT\cap [\tau]^\preceq$
such that $(\Psi^{\h\tau}\uhr \h n)\downarrow$
\begin{align}\nonumber
 \text{ which is $  \cT\cap [\tau]^\preceq\cap \Psid(2^{\h n})$.}
\end{align}
Note that there must be some 
$\tau^*\in B\cap T$ so that 
\begin{align}\label{mhs-eq522}
\text{the set
$ \cT\cap [\tau^*]^\preceq\cap \Psid(2^{\h n})$
is not $8N\h p$-\bigdnr\  over $\tau^*$}
\end{align}
To see this, suppose such $\tau^*$ does not exist.
Then consider the union of the set (\ref{mhs-eq522})$_\tau$
over $\tau\in B\cap T$,
which by $8N\h p$-\bigdnr\  over $\tau$
of the set (\ref{mhs-eq522})$_\tau$
and by $8N\h p$-\bigdnr\  over $\sigma$ of the set $B\cap T$,
is $8N\h p$-\bigdnr\  over $\sigma$
(recall bushy tree combinatorial  \Cref{mhs-lembushyconcatenation22}).
However,  combine 
(\ref{mhs-eq422}) and definition 
of the set (\ref{mhs-eq522})$_\tau$,
this union
is a subset of 
$$
\Psid(2^{\h n}\setminus W^\sigma_{\h n,4\h p})\cap \cT,
$$
a contradiction to \Cref{mhs-claimkey22}.

Consider the set $\h T$ of $\h\tau\in T\cap [\tau^*]^\preceq$
so that 
$$
\text{the set $ \cT\cap [\tau^*]^\preceq\cap \Psid(2^{\h n})$
is  $8N\h p$-\smalldnr\ over every string in  $[\tau^*,\h\tau]$.
}
$$
By bushy tree combinatorial \Cref{mhs-lembushyprune22} and \Cref{mhs-lembushymeasure22}
(and since $p>8N\h p+2q$),
$\h T$ is a 
 pruned tree (rooted at $\tau^*$)  
such that $\cT\setminus \h T$
is $(8N\h p+q)$-\smalldnr\ over every $\h\tau\in \h T$.
But $(\cT\cap [\tau^*]^\preceq, \h T)$
is an extension of $(\cT,T)$
that forces $\Psi^G$ to be non total
(check that $\tau^*, \h p := p, \h q:= (8N\h p+q)$ 
witnesses that $(\cT\cap [\tau^*]^\preceq, \h T)$ is a condition),
a contradiction to the hypothesis of \Cref{mhs-lemkey22}.

\end{proof}

Now   consider the set $\h T$ of $\tau\in T\cap [\sigma]^\preceq$
so that 
the following
set is $(8N\h p+q)$-\smalldnr\ over every string in $[\sigma,\tau]$,
$$\bigg(\bigcup_{n\geq \t n}\Psid(2^n\setminus W^\sigma_{n,4\h p})\bigg)\cap \cT. $$
By \Cref{mhs-claimkey222} and using 
bushy tree combinatorial  \Cref{mhs-lembushyprune22} and \Cref{mhs-lembushymeasure22},
we have $\h T$ is a pruned tree rooted at $\sigma$ so that 
$\cT\setminus \h T$ is $(8N\h p+2q)$-\smalldnr\ over every $\tau\in \h T$.
Clearly $(\cT\cap [\sigma]^\preceq,\h T)$ is a condition
(witnessed by $\sigma, p$ and $8N\h p+2q$)
such that every $X\in [\h T]$ satisfies $$
\Psi^X\text{ is non total or }\Psi^X\in \cap_{n\geq \t n}[W^\sigma_{n,4\h p}].
$$
This is a contradiction to the hypothesis of   \Cref{mhs-lemkey22}.
Thus we are done proving  \Cref{mhs-lemkey22}.

\end{proof}

  \Cref{mhs-lemkey22} entails 
Again,
the following lemma entails $2$ splits for all elements of $T\cap \omega^\ell$.

\begin{lemma}[$2$-split for all]
\label{mhs-lemkeyforall22}
Suppose there is no extension of 
$(\cT,T)$ satisfying
the ``non total or  computable" clause of
 $\mcal R_\Psi$.
For every $\ell>|\eta|$,   
there are infinitely many $n\in\omega$
such that  for some partition $V_0,V_1$ of $2^n$,
$\Psid(V_i)\cap T$
is $ \h p$-\bigdnr\  over $\sigma$ for all $i\in 2$
and all $\sigma\in T\cap \omega^\ell$.

\end{lemma}
\begin{proof}
Given $\t n\in\omega$, we show the existence of a desired $n $ with $n>\t n$.
Let $N:=2+\log_2|T\cap\omega^\ell|$.
For each $\sigma\in T\cap \omega^\ell$,
let $n_\sigma>\t n$
and mutually disjoint sets
$V_{\sigma,0},\cdots, V_{\sigma,N-1}\in \Ld^\sigma_{n_\sigma,4\h p}$
be promised by   \Cref{mhs-lemkey22}.
Since $4\h p>2\h p+q$,
by bushy tree combinatorial   \Cref{mhs-lembushymeasure22} item (1), for all $\sigma\in T\cap \omega^\ell$
and all $\h N<N$,
\begin{align}\nonumber
\text{the set $\Psid(V_{\sigma,\h N})\cap T$ is
$2\h p$-\bigdnr\  over $\sigma$ .
}
\end{align}

We firstly extend $V_{\sigma,\h N}$ to an identical length
 $n $ where $ n$ is any integer greater than $ n_\sigma$ for all $\sigma\in T\cap \omega^\ell$.
Suppose 
\begin{align}\nonumber
\text{set $B_{\sigma, \h N}\subseteq T$ witnesses $2\h p$-\bigdnr\  over $\sigma$
of $\Psid(V_{\sigma,\h N})\cap T$.
}
\end{align}
Note that 
for every $\tau\in B_{\sigma,\h N}$,
we may assign a $2\h p$-\bigdnr\  over $\tau$ set $B_{\tau,\h N}\subseteq T$
so that $(\Psi^{\h\tau}\uhr n )\downarrow$
for all $\h\tau\in B_{\tau,\h N}$
(otherwise there would be an extension
of $(\cT, T)$ forcing $\Psi^G$ to be non total, a contradiction
to hypothesis of this lemma).
In a word,  for all $\sigma\in T\cap \omega^\ell$
 and all $\h N<N$, 
 $$\text{the set }\Psid( [V_{\sigma,\h N}]^{=n})\cap  T
 \text{ is }2\h p\text{-\bigdnr\  over $\sigma$}.$$
So by bushy tree combinatorial  \Cref{mhs-lembushymeasure22} item (1),
for every 2-partition of $[V_{\sigma,\h N}]^{=n}$,
the set $\Psid( \text{some part})\cap  T$
is $\h p$-\bigdnr\  over $\sigma$.
Therefore, if we partition $[V_{\sigma,\h N}]^{=n}$ into two parts uniformly randomly,
then for each $i\in 2$, 
\begin{align}
\mathbb P\bigg(\text{$\Psid( \text{the $i^{th}$ part} )\cap T$ is
$\h p$-\smalldnr\ over $\sigma$}\bigg) \leq 1/2.
\end{align}
Thus, by mutually disjoint of $(V_{\sigma,\h N}:\h N<N)$,
  let $V_0,V_1$ be a uniformly random partition of $2^n$, we have
  for every $\sigma\in T\cap \omega^\ell$ and every $i\in 2$,
\begin{align}\nonumber
\mathbb P\bigg(\text{$\Psid(V_i)\cap T$ is
$\h p$-\smalldnr\ over $\sigma$}\bigg) \leq 2^{-N}.
\end{align}
Thus, by Borel-Cantelli lemma,
\begin{align}
&\mathbb P\bigg((\exists \sigma\in T\cap \omega^\ell, i\in 2)
\ \ \ \text{$\Psid(V_i)\cap T$ is
$\h p$-\smalldnr\ over $\sigma$}\bigg)\\ \nonumber
 \leq &2|T\cap \omega^\ell|\cdot 2^{-N}<1.
\end{align}
The last inequality follows by our setting for $N$ ($=N_{\cT^*}(\ell)$).
This verifies the conclusion of \Cref{mhs-lemkeyforall}.

\end{proof}

Repeatedly applying   \Cref{mhs-lemkeyforall22}, we have
\begin{lemma}
[Repeating   \Cref{mhs-lemkeyforall22}]
\label{mhs-lemkey222}
Suppose there is no extension of 
$(\cT,T)$ satisfying
the ``non total or  computable" clause of
 $\mcal R_\Psi$.
For every $\ell\geq |\eta|$,
there are infinitely many $n\in\omega$,
mutually disjoint sets $(U_\sigma\subseteq 2^n:\sigma\in T\cap \omega^\ell)$
 and a finite $\h p$-bushy
tree $T_\sigma\subseteq T$
rooted at $\sigma$ for each $\sigma\in T\cap \omega^\ell$
such that $(\Psi^\tau\uhr n)\downarrow\in U_\sigma$
for all $\tau\in \ell(T_\sigma)$ and all $\sigma\in T\cap \omega^\ell$.

\end{lemma}
\begin{proof}
Same as \Cref{mhs-lemkey2}

\end{proof}

We are now ready to prove Extension  
\Cref{mhs-lemextkey22}.

\noindent\textbf{Constructing $\h\cT $:  Step $t$.}
\begin{itemize}
\item Wait for a moment that    \Cref{mhs-lemkey222} happens to
some pair $(\sigma,A_\sigma)$
receiving attention,
witnessed by finite $(\h p-q)$-\bushy\ trees $\cT_\sigma$
and $\h p$-\bushy\ trees $(T_{\t\sigma}:\t\sigma\in\ell(\cT_\sigma))$ with $T_{\t\sigma}$ rooted at $\t\sigma$. 
\item 
Then add $(T_{\t\sigma}:\t\sigma\in\ell(\cT_\sigma))$ to $\h\cT_{t-1}$ obtaining $\h\cT_t$.

\item Declare $A_\sigma\setminus \ell(\cT_\sigma)$
leaves of $\h\cT$.
\item For each $\t\sigma\in \ell(\cT_\sigma)$, set $A_{\t\sigma}:= \ell(T_{\t\sigma})$
and declare $(\t\sigma, A_{\t\sigma})$ receiving attention.
\end{itemize}
Define 
\begin{align}\label{mhs-eqdefS22}
\text{$\h\cT:= \cup_t\h\cT_t$.
}
\end{align}
\noindent\textbf{Verification.}
We only write down the part concerning 
generalized bushy tree combinatorics.

\begin{claim}\label{mhs-claimpropertyS22}
The following holds:
\begin{enumerate}
  \item $\h\cT$ is $\h p$-bushy (since whenever it grows it grows a $\h p$-bushy tree);
  \item $\h\cT$ is \strongcomp.
  \item The function $\h p,2q$ satisfies (\ref{mhs-eqhyppq022}).
\end{enumerate}
\end{claim}
\begin{proof}
Same as \Cref{mhs-claimpropertyS}.
\end{proof}

\begin{claim}\label{mhs-claimforceR22}
For every $X\in [\h\cT]$, $\Psi^X\geq_T X$.
\end{claim}
\begin{proof}
Same as \Cref{mhs-claimforceR}.
\end{proof}
 
\noindent\emph{Smallness of leaves of $\h S$.}
Again, there are two types of leaves of $\h S$,
\begin{itemize}
\item those that are declared to be leaves
(denote this set of leaves  as $L_d$);
\item the
others (denote this set of leaves as $L_o$)
which is the union of $A_\sigma$
so that $(\sigma,A_\sigma)$ receives attention
but is not addressed.
\end{itemize}
\noindent 
Again, 
we have $$
L_o\subseteq [\cT\setminus T]^\preceq.
$$
Therefore $L_o$ is $q$-\smalldnr\ over $\sigma$
for all $\sigma\in T$
(since   $[\cT\setminus T]^\preceq$ is
\footnote{Since $\cT\setminus T$ is $q$-\smalldnr\ over $\sigma$
(when $\sigma\in T$),
so its upward closure $[\cT\setminus T]^\preceq$
is also $q$-\smalldnr\ over $\sigma$,
by   bushy tree combinatorial Lemma \ref{mhs-lembushyprune22} item (1).}
).

\noindent \emph{Defining the core.}
 Let $\h T $ be 
 \begin{align}\label{mhs-eqdefT22}
 &\text{the set of $\sigma\in \h\cT\cap T$
 such that }\\ \nonumber
 &\text{$L_d$ is $q$-\smalldnr\ over
 every string in $[\eta,\sigma]$.
}
\end{align}

\begin{claim}\label{mhs-claimpropertyT22}
We have 
\begin{enumerate}
\item $\h T$ is pruned;
\item $\h\cT\setminus\h T$ is $2q$-\smalldnr\ over every $\sigma\in \h T$.
\end{enumerate}
\end{claim}
\begin{proof}

We firstly note that 
\begin{align}\label{mhs-eqsmallLd22}
\text{$L_d$ is $q$-\smalldnr\ over $\eta$.}
\end{align}
Let $L_{d,t}$ denote the set of strings 
that has been declared leaves of $\h\cT$
before moment $t$.
Since bigness (by its definition) must be witnessed by a finite set,
it suffices to show that 
$L_{d,t}$ is $q$-\smalldnr\ over $\eta$
for all $t\in\omega$.
Suppose otherwise $L_{d,t}$ is $q$-\bigdnr\  over $\eta$
witnessed by $q$-\bushy\ tree $T_q$ rooted at $\eta$,
while $L_{d,t-1}$ is not.
Suppose it is $(\sigma, A_\sigma)$ and 
$\cT_\sigma$ that makes this change,
so by our construction of $\h S$,
$$L_{d,t}= L_{d,t-1}\cup (A_\sigma\setminus \ell(\cT_\sigma)).$$
Since $\ell(T_q)\subseteq L_{d,t}$
so
 $$\ell(T_q)\cap [\sigma]^\preceq\subseteq A_\sigma\setminus \ell(\cT_\sigma)
 \text{ and }
 \ell(T_q)\setminus [\sigma]^\preceq\subseteq L_{d,t-1}.$$
Since $A_\sigma\setminus \ell(\cT_\sigma) $ 
is $q$-\smalldnr\ over $\sigma$
(recall from our construction)
and $T_q$ is $q$-\bushy.
Therefore, 
$$\ell(T_q)\cap [\sigma]^\preceq = \emptyset.$$
Thus, $\ell(T_q)\subseteq L_{d,t-1}$,
a contradiction to $q$-\smalldnr\ of $L_{d,t-1}$ over $\eta$.

For item (1):
Let $\sigma\in \h T$.
We firstly note that $\sigma$ cannot be a leaf of $\h\cT$.
Since $L_d$ is $q$-\smalldnr\ over $\sigma$,
$\sigma\notin L_d$.
Since $L_o\subseteq \cT\setminus T$
while $\h T\subseteq T$, so $\sigma\notin L_o$.
So $\sigma$ is not a leaf of $\h\cT$.

Combine with   $\h p$-\bushy\ of $\h\cT$,
let $B_\sigma$ be the set of $a\in \omega$
such that $\sigma a\in \h\cT $, we have
\begin{align}\label{mhs-eq32}
\nu_{|\sigma|}\big ( B_\sigma\big)\geq \h p(|\sigma|).
\end{align}
Let $A_\sigma$ be the set of $a\in \omega$
such that $L_d$ is $q$-\bigdnr\ over $\sigma a$,
we have 
\begin{align}\label{mhs-eq33}
\nu_{|\sigma|}(A_\sigma)<q(|\sigma|)
\end{align}
 since $L_d$ is $q$-\smalldnr\ over $\sigma$
 (and by bushy tree combinatorial \Cref{mhs-lembushyconcatenation22}).
Let $\t A_\sigma$
be the set of $a\in\omega$
such that 
$\sigma a\in \cT\setminus T$,
we have  
\begin{align}\label{mhs-eq34}
\nu_{|\sigma|}(\t A_\sigma)<q(|\sigma|)
\end{align}
 since $\cT\setminus T$
is $q$-\smalldnr\ over $\sigma$.
Therefore, by (\ref{mhs-eq32})(\ref{mhs-eq33})(\ref{mhs-eq34})
(and sub additive of $\nu_{|\sigma|}$),
 let $\h B_\sigma$
be the set of $a\in\omega$
such that $\sigma a\in \h T$,
we have,
$$
\nu_{|\sigma|}(B_\sigma\setminus (A_\sigma\cup \t A_\sigma))\geq 
\h p(|\sigma|)-2q(|\sigma|)>0.
$$
 Thus, $\h T$ is pruned. 

For item (2): Same as that of \Cref{mhs-claimpropertyT}.

\end{proof}

We have demonstrated
(in \Cref{mhs-lemkey22}, \Cref{mhs-lemkeyforall22} etc) that 
the proof of \Cref{mhs-th0} can be copied here
to be a proof of \Cref{mhs-th022}.
Thus we are done proving \Cref{mhs-th022}.

\section{Which $\msf{DNR}_h$ encodes
\ehd}
\label{dnrencode-sectionehd}

In this section, we study for  
which function $h\in\omega^\omega$
does $\msf{DNR}_h$ \encode\ which 
\ehd$_{\geq \alpha}$.

\def\Encode{Encode}
\subsection{\Encode\ result}
\label{dnrencode-secencode}
For the \encode\ direction, we have
\begin{theorem}\label{dnrencode-prop0}
Let computable non decreasing function $h\in\omega$
so that for some $0\leq \varepsilon <1$, $$\lim_{n\rightarrow \infty}\log h(n)/\log n\rightarrow \varepsilon.$$
Then there exists a partial computable $x\in \omega^{\subseteq \omega}$
such that every  $\msf{DNR}_h$-solution to $x$ computes
a real of hausdorrf dimension $\geq 1-\varepsilon$.
\end{theorem}
\begin{proof}
\noindent\textbf{Intuition.}
For each length $n\in\omega$,  
let $V_n$ denote the set of strings $\rho\in 2^n$
with low $K$-complexity, namely $<n-\varepsilon n$
(or $<n-o(n)$ when $\varepsilon = 0$ respectively).
Every solution $Y$ will recognize 
a superset $\h V_n$ of $V_n$.
To this end,
we partition the interval $[2^n,2^{n+1})$
into $2^{n-\varepsilon n}$ many intervals
$(I_{n,m}: m<2^{n-\varepsilon n})$
each of length $2^{\varepsilon n}$
so that $Y\uhr I_{n,m}$
will recognize a subset of $2^n$
(which includes a low $K$-complexity string) with small size.
Then $\h V_n$ will be the union of these recognized sets.



\begin{lemma}\label{dnrencode-lem0}
Let $n\in\omega$
be sufficiently large;
let integer interval $I\subseteq [2^n,2^{n+1})$
and $N\in\omega$
so that $$N,|I|\geq 5n h(2^{n+1}).$$
Then there exists an assignment 
$2^n\ni\rho\mapsto x_\rho\in h^I$
 such that for every $\sigma\in h^I$,
$$\big|\big\{\rho\in 2^n: x_\rho\in \msf{DNR}^{\sigma}_h\big\}\big|\leq N$$

\end{lemma}
\begin{proof}
For each $\rho\in 2^n$,
select $x_\rho\in h^I$ uniformly randomly.
Fix a $\sigma\in h^I$ and $\rho\in 2^n$,
note that
\begin{align}\nonumber
\mathbb P(x_\rho\in \msf{DNR}^\sigma_h)\leq &
\prod_{i\in I}(1-\frac{1}{h(i)})\\ \nonumber
\leq& \prod_{i\in I} \exp\{-1/h(i)\}\\ \nonumber
\leq& \exp\bigg\{-\frac{|I|}{ h(2^{n+1})}\bigg\}.
\end{align}
So fix $N$ many strings $\rho_0,\cdots,\rho_{N-1}$ in $2^n$,
\begin{align}\nonumber
\mathbb P( \msf{DNR}^\sigma_h\text{ contains }
x_{\rho_0},\cdots, x_{\rho_{N-1}})\leq
\exp\bigg\{-\frac{N|I|}{ h(2^{n+1})}\bigg\}.
\end{align}
By Borel-Cantelli lemma, 
\begin{align}\nonumber
&\mathbb P\bigg(\big|\big\{\rho\in 2^n: x_\rho\in \msf{DNR}^\sigma_h\big\}\big|\geq N\bigg)
\leq 2^{nN}\cdot \exp\bigg\{-\frac{N|I|}{ h(2^{n+1})}\bigg\}.
\end{align}
So
\begin{align}\nonumber
 &\mathbb P\bigg(\ (\exists \sigma\in h^I)|\big\{\rho\in 2^n: x_\rho\in \msf{DNR}^\sigma_h\big\}\big|\geq N\bigg)\\ \nonumber
\leq& \big( h(2^{n+1})\big)^{|I|}2^{nN}\cdot \exp\bigg\{-\frac{N|I|}{ h(2^{n+1})}\bigg\}\\ \nonumber
\leq& 2^{ n|I|}2^{nN}\cdot  \exp \{-2.5 nN-2.5n|I|\}\\ \nonumber
<&1.
\end{align}

This justifies the existence of $(x_\rho\in h^I:\rho\in 2^n)$.

\end{proof}

\noindent\textbf{Construct the instance.}
Fix a computable sequence $(k_n\in\omega:n\in\omega)$
with\footnote{Since $\log h(2^n)/n\rightarrow\varepsilon$ such sequence exists.}
\begin{align}\nonumber
\text{$k_n/n\rightarrow\varepsilon$ 
and yet   $2^{k_n}\geq 5n^3 h(2^{n+1})$}.
\end{align}
Let $V_n$ be the set of $\rho\in 2^n$ so that $K(\rho)\leq n-k_n$.
To construct the instance $x\in h^{\subseteq\omega}$,
partition the interval $[2^n,2^{n+1})$ into 
$2^{n-k_n}$ many intervals $(I_{n,m}: m<2^{n-k_n})$ (so each is of length $2^{k_n}$)
and partial computably\footnote{Since $V_n$ is c.e. uniformly in $n$,
this assignment is indeed partial computable.} assign each $\rho\in V_n$
to some of these intervals, denoted as $I_\rho$
(where $I_\rho$ are distinct)
and 
\footnote{On the intervals that has never been assigned to any string,
$x$ is undefined. Note that $x$ is partial computable
since the assignment of interval is partial computable.}
\begin{align}\nonumber
\text{define $x\in\omega^{\subseteq\omega}$
so that $x\uhr I_\rho := x_\rho $ where $x_\rho$
is given by \Cref{dnrencode-lem0}.}
\end{align}

\noindent\textbf{Verification}.
Let arbitrary $\msf{DNR}_h$ solution $Y\in\omega^\omega$
of $x$.
Let $\h V_n$ be the set of $\h\rho\in 2^n$
so that
\begin{align}\nonumber
\text{ for some $m<2^{n-k_n}$,
$x_{\h\rho}\in \msf{DNR}^{Y\uhr I_{n,m}}_h$.}
\end{align}
Note that for every $\rho $ with $K(\rho)\leq n-k_n$,
there is some $m$ such that $x\uhr I_{n,m} = x_\rho$
\footnote{There are less than $2^{n-k_n}$ many strings $\rho$ with $K(\rho)\leq n-k_n$
and there are $2^{n-k_n}$ many prepared intervals for them.}
(therefore $Y\uhr I_{n,m}\in\msf{DNR}^{x_\rho}_h$),
so $x_\rho\in \msf{DNR}^{Y\uhr I_{n,m}}_h$. i.e., $\h V_n\supseteq V_n$
which means 
\begin{align}\nonumber
&\text{every member of $2^\omega\setminus(\cup_{n\geq \t n}[\h V_n])$}\\ \nonumber
&\text{has effective hausdorrf dimension $\geq 1-\varepsilon$ (for every $\t n$).}
\end{align}
On the other hand, by \Cref{dnrencode-lem0} (where we set $N:= 5nh(2^{n+1})$),
\begin{align}
\mu(\h V_n) = 2^{-n}|\h V_n|\leq 
 2^{-n}\cdot N\cdot 2^{n-k_n}\leq n^{-2}
\end{align}
Pick $\t n$ sufficiently large
and let $$Q:= 2^\omega\setminus (\cup_{n\geq \t n}[\h V_n]).$$
Note that for every $\rho\in 2^{<\omega}$,
$\mu(Q\cap [\rho])$ is $Y$-computable
(since $\mu\big(\cup_{n> \h n}[\h V_n]\big)\leq \h n^{-1}$ for all $\h n\geq \t n$).
Thus, $Y $ compute some member of $  Q$
which is obviously of effective hausdorrf dimension
$\geq 1-\varepsilon$ as its $n$-length prefix admits $K$-complexity
greater than $n-k_n\rightarrow (1-\varepsilon) n$.

\end{proof}

\begin{corollary}\label{dnrencode-coroencodeehd}
For $0<\epsilon<1$,
we have $\msf{DNR}_{n^{1-\epsilon}}$ \encode\
\ehd$_{\geq \epsilon}$;
and $\msf{DNR}_{n^{o(1)}}$ \encode\ \ehd$_1$.

\end{corollary}
\begin{proof}
Directly from \Cref{dnrencode-prop0} where
we take $\epsilon = 1-\varepsilon$.
\end{proof}

\subsection{Non \encode\ for \ehd$_1$}
\label{dnrencode-secnonencodeone}
For the non \encode\  direction:

\begin{theorem}\label{dnrencode-prop1}
Let computable non decreasing function $h\in\omega^\omega$
so that $$\limsup_{n\rightarrow \infty}\log h(n)/\log n>0.$$
Then 
for every $x\in\omega^\omega$, there exists
a $\msf{DNR}_h$-solution $G$ to $x$ such that 
$G$ dose not compute any real of effective hausdorrf dimension
1. i.e., $\msf{DNR}_h$ does not \encode\ \ehd$_1$.
\end{theorem}

\begin{proof}

Similarly as Theorem \ref{mhs-th0},
we will construct a sequence of forcing condition
each extending the previous one and each forces a requirement
so that in the end, all requirements are satisfied.

A \emph{condition}
for \Cref{dnrencode-prop1}
is a pair $(\eta,T)$
so that 
\begin{enumerate}
\item $\eta$
is a finite string in  $ \msf{DNR}^x_h$;
\item $T$ is a pruned homogeneous tree, rooted at some string in $\msf{DNR}^\eta_h$.
This simply means there
is a sequence of finite 
sets denoted  $(T(\ell):\ell\in\omega)$
with $T(\ell)\subseteq h(\ell) $  such that $T\cap \omega^\ell = \prod_{\h\ell<\ell}T(\ell)$
for all $\ell\in\omega$.

 \item  Moreover, for some $q\in\omega$, $T$ 
is \emph{$q$-thin} in the sense 
$\max_\ell |T(\ell)|\leq q$. 
We refer to $\max |T(\ell)|$ as the \emph{width} of $T$.
\end{enumerate}
We emphasize that there is no   restriction on the complexity of  $T$.
For a set $T$ of partial strings, let 
$\msf{DNR}^T_h$ denote $\cap_{\sigma\in T}\msf{DNR}^\sigma_h$.
i.e., The set of common solutions of members of $T$.
A condition $(\sigma,T)$
is seen as the set of candidates of the solution $G$
we are constructing, namely 
\footnote{Here, unfolding the definition,
 $\msf{DNR}^{T}_h\cap\omega^\omega$ is the set of $G\in \omega^\omega$
 such that $G(\ell)\in h(\ell)\setminus T(\ell)$ for all $\ell\in\omega$. }
$$
[\eta]\cap \msf{DNR}^{T}_h.
$$
Denote the set by $[\eta, T]$
and the prefix of this set as $(\eta,T)$.
An example of condition
is $$(\bot, \{x\uhr n:n\in\omega\}).$$
A condition $d_1$ \emph{extends} condition $d_0$ 
iff $[d_1]\subseteq [d_0]$.
A condition $d$ satisfies a requirement iff every 
member of $[d]$ satisfies the requirement.
Let $$\text{rational \ \ }0<\epsilon< \limsup_n \log h(n)/\log n 
\text{\ \  and \ \ }1>\varepsilon > 3/4\vee (1-\epsilon/3).$$
For each Turing functional $\Psi$ and $\t n\in\omega$,
we will construct $G$ satisfying 
the following requirement
\begin{align}\nonumber
\mcal R_{\Psi,\t n}:&\text{ either $\Psi^G$ is non total}\\ \nonumber
&\text{ or $K(\Psi^G\uhr   n)<\varepsilon   n+2\log_2   n$
for some $  n\geq \t n$}
\end{align}

Clearly, it suffices to show that
we can we extend a given condition to satisfy a given requirement.
\begin{lemma}[Extension]
\label{dnrencode-lemext}
Given any nonempty\footnote{Meaning $[\eta,T]$ is nonempty.} condition $(\eta, T)$,
any $\t n\in\omega$,
there is a nonempty extension satisfying 
requirement $\mcal R_{\Psi,\t n}$.
\end{lemma}
\begin{proof}

Naturally, we look at the behaviour of $\Psi$
by looking at how ``large" is $\Psi^{-1}(V)$
for each $V\subseteq 2^n$ and each $n\in\omega$.
Where ``large" is defined as avoidable by some tree as in the definition of 
  condition.
  More precisely, in proof of \Cref{dnrencode-lemext},
  a \emph{candidate } tree is a tree as in the definition of condition. i.e.,
  A pruned homogeneous tree with identical root
  as $T$ and is $q$-thin.
  Consider the collection $\mcal L_n$
  of $V\subseteq 2^n$ such that 
  \begin{align}\nonumber
  &\text{for every candidate tree $\h T$,
  there exists }\\ \nonumber
  &\text{a  $\sigma\in (\eta,\h T)$
  such that $\sigma\in \Psi^{-1}(V)$.}
  \end{align}

\noindent\textbf{Case 1.}
For infinitely many $n\in\omega$,
we have $h(2^{n/2})\geq 2^{\epsilon n/2}$
and there is a $V_n\in \mcal L_n$
such that $|V_n|\leq 2^{\varepsilon n}$.

Clearly (by compactness) $\mcal L_n$ is c.e. unifromly in $n$.
So in this case, since $h(2^{n/2})\geq 2^{\epsilon n/2}$
for infinitely many $n$,
there is a computable sequence $(V_n\subseteq 2^n:n\in J)$
(where $J$ is computable and infinite)
each being a witness of the Case 1 hypothesis.
Clearly for every sufficiently large $n\in J$
(so $n>\t n$), every $\rho\in V_n$,
\begin{align}\nonumber
K(\rho)&\leq K(n)+\log_2|V_n|+O(1)\\ \nonumber & \leq K(n)+\varepsilon n+O(1)
<\varepsilon n+2\log_2 n.
\end{align}
The last inequality follows by sufficiently large of $n$.
Pick such $n$
and unfolding the definition of $V_n\in \mcal L_n$
(and noticing that $T$ is itself a candidate tree),
there exists a $\sigma\in (\eta,T)$
such that $\sigma\in\Psi^{-1}(V_n)$
(so $K(\Psi^\sigma\uhr n)<\varepsilon n+2\log_2 n$).
We extend the condition according to $\sigma$.
More specifically, let
let $$\h T:= T\cap [\text{some string in }T\cap \omega^{|\sigma|}]^\preceq.$$
Note that $(\sigma,\h T)$ is an extension of $(\sigma, T)$
satisfying requirement $\mcal R_{\Psi,\t n}$.

\ \\

\noindent\textbf{Case 2.}
For infinitely many $n\in\omega$,
we have $h(2^{n/2})\geq 2^{\epsilon n/2}$
and 
there is no $V_n\in \mcal L_n$
such that $|V_n|\leq 2^{\varepsilon n}$.

For the given condition,
we may assume $|\eta|$ is sufficiently large
(depending on $h$) so $h(|\eta|)>6q$
otherwise extend $\eta$ to achieve this
(where $q\in\omega$ is such that $T$ is $q$-thin).
Let $n\in\omega$ be sufficiently large so 
\Cref{dnrencode-lemcomb} applies.
That is, for some 
cover $\mcal C$ of $2^n$
with $|V|\leq 2^{\varepsilon n}$ and $V \notin \mcal L_n$ for each $V\in\mcal C$,
some candidate trees $T_V$
 witnessing $V \notin \mcal L_n$ for each $V\in\mcal C$,
 we have 
\begin{align}\label{dnrencode-eqnonempty}
 [\eta]\cap \msf{DNR}^{T}_h\cap (\cap_{V\in\mcal C}\msf{DNR}^{T_V}_h)\ne\emptyset.
 \end{align}
But let $\h T$ be the
pruned homogeneous tree generated by $(T_V:V\in\mcal C)$ and $T$,
i.e., $$ \h T(\ell) = T(\ell)\cup\ (\cup_{V\in\mcal C} T_V(\ell)) ,$$ 
we have
\begin{align}\label{dnrencode-eqnonempty2}
\msf{DNR}^{\h T}_h =\msf{DNR}^{T}_h\cap( \cap_{V\in\mcal C}\msf{DNR}^{T_V}_h).
\end{align}
Clearly $\h T$ is $q(|\mcal C|+1)$-thin. 
So $(\eta, \h T)$ is a
  condition extending 
$(\eta, T)$ that is nonempty (by (\ref{dnrencode-eqnonempty})(\ref{dnrencode-eqnonempty2})).
But  for every $X\in [\eta,\h T]$,
\begin{align}
&\text{since $X\in [\eta]\cap \msf{DNR}^{T_V}_h$ for all $V\in\mcal C$,}\\ \nonumber
&\text{we have 
$\Psi^X\notin [V ]$ for all $V\in\mcal C$.}
\end{align}
Combine with $\mcal C$ being a cover of $2^n$, we have $\Psi^X $ is not total. i.e.,
Considition $(\eta,\h T)$ satisfies
the ``non total" clause of  requirement $\mcal R_{\Psi, \t n}$.
Thus we are done for Case 2.

There are only two cases (since there are infinitely 
many $n\in\omega$ so that $h(2^{n/2})\geq 2^{\epsilon n/2}$), thus we are done for \Cref{dnrencode-lemext}.

\end{proof}
It remains to prove the following combinatorial lemma
 completing the proof of Case 2 of \Cref{dnrencode-lemext}.

\begin{lemma}[Combinatorial Lemma]
\label{dnrencode-lemcomb}
Let $n\in\omega$ be sufficiently large
(depending on $q$)
and let $M:= 2^{n/2}$.
Suppose  $h(M)\geq M^\epsilon$ and $h(|\eta|)>6q$.
For each $V\subseteq 2^n$ with $|V|\leq 2^{\varepsilon n}$,
let $T_V$ be a pruned homogeneous tree rooted at the root of $T$
that is $q$-thin.
Then there exists a cover $\mcal C\subseteq \mcal P(2^n)$
of $2^n$ with $|V |\leq 2^{\varepsilon n}$ for 
each $V\in\mcal C$
such that 
$$
[\eta]\cap\msf{DNR}^{T}_h\cap (\cap_{V\in \mcal C} \msf{DNR}^{ T_V}_h)\ne\emptyset.
$$
\end{lemma}
\begin{proof}
Let $\mcal V$ denote the collection of $V\subseteq 2^n$
with size (exactly) $2^{\varepsilon n}$.
We will define $\mcal C$ so that 
\begin{align}\label{dnrencode-eqsizeC}
|\mcal C|\leq 3n2^{(1-\varepsilon)n}.
\end{align}
Therefore, whatever $\mcal C$ is,
above level $M$ need not worry since for all $\ell>M$
\begin{align}\nonumber
|T(\ell)\cup\big( \cup_{V\in\mcal C}T_V(\ell)\big)|&<q (|\mcal C|+1)\\ \nonumber
&\leq q\cdot4n2^{(1-\varepsilon)\cdot n}\\ \nonumber
\text{
since }\varepsilon\geq 1-\epsilon/3\ \ \ \ &<2^{(\epsilon/2)\cdot n}\leq M^\epsilon\leq h(M)<h(\ell).
\end{align}

For each $|\eta|\leq \ell\leq M$,
select $F_\ell\subseteq h(\ell)$
of size $3q$ uniformly randomly.
Note that for each $V\in\mcal V$, each $|\eta|\leq \ell\leq M$
(since $h(\ell)>6q$ and $|T_V(\ell)|\leq q$),
$$\mathbb P\big(F_\ell\cap T_V(\ell) =\emptyset\big)>2^{-3q}.$$
Therefore, 
for each $V\in\mcal V$,
$$
\mathbb P\bigg(\ \ (\forall |\eta|\leq\ell\leq M)\ \ F_\ell\cap T_V(\ell)=\emptyset\bigg)
>2^{-3qM}
$$
Thus, there exists a sequence $(F_\ell\subseteq h(\ell): |\eta|\leq \ell\leq M)$
such that 
\begin{align}\label{dnrencode-eq1}
&\text{there are more than $2^{-3qM}\cdot |\mcal V|$
many $V\in\mcal V$ such that }\\ \nonumber
&F_\ell\cap T_V(\ell)=\emptyset\text{ for all }|\eta|\leq \ell\leq M.
\end{align}
Let $\mcal{\h V}$ be the collection of such $V\in\mcal V$.

We will
inductively define
\begin{itemize}
\item  a sequence 
of sets $V_0,\cdots, V_{N-1}\in\mcal{\h V}$
(not necessary mutually different) so that 
$N< 3n2^{(1-\varepsilon)n}$; moreover, 
\item let
$  V_N:= 2^n\setminus (\cup_{\h N<N}V_{\h N})$
(which is not necessary a member of $\mcal{\h V}$),
we have $$|V_N|\leq 2^{\varepsilon n}.$$
\end{itemize}
This will make $\{V_0,\cdots, V_N\}$ a desired cover of $2^n$.
To define  $V_0$,
let it be an arbitrary member of $\mcal{\h V}$.
Let $W:= 2^n\setminus V_0$.
The following Claim promised a desired $V_1$.
\begin{claim}\label{dnrencode-claim0}
For any set $W\subseteq 2^n$ with $|W|\geq 2^{\varepsilon n}$,
there exists a $V\in \mcal{\h V}$
such that $$|W\setminus V|\leq (1-\frac{1}{2}\cdot 2^{-(1-\varepsilon)n})|W|.$$

\end{claim}
\begin{proof}
This is simply because 
if we select $V\in\mcal V $ uniformly randomly,
then the chance this inequality does not hold is too small
(compared to $|\mcal{\h V}|/|\mcal V|$).
More precisely,
let $V\subseteq 2^n$
of size $2^{\varepsilon n}$ be uniformly random.
By the multiplicative Chernoff bound for sampling without replacement,
which follows from Hoeffding's comparison theorem
\cite[Theorem~4]{Hoeffding1963}, we have,
for all $0<\delta<1$,
\begin{align}\label{dnrencode-eqchernoff}
\mathbb P\bigg(|V\cap W|\leq (1-\delta)\mathbb E(|V\cap W|)\bigg)\leq \exp(-\frac{\delta^2\mathbb E(|V\cap W|)}{2}).
\end{align}
On the other hand,
obviously
\begin{align}\label{dnrencode-eq0}
\mathbb E(|V\cap W| = 2^{-(1-\varepsilon )n}|W|.
\end{align}
Thus, the probability that the claimed inequality does not holds
is bounded by:
\begin{align}\label{dnrencode-eq2}
\mathbb P\bigg(|W\setminus V|> (1-\frac{1}{2}\cdot 2^{-(1-\varepsilon)n})|W|\bigg)
&\overset{(\ref{dnrencode-eq0})}{=}
\mathbb P\bigg(|V\cap W|\leq \frac{1}{2}\cdot \mathbb E(|V\cap W| )\bigg)
\\ \nonumber
&\overset{(\ref{dnrencode-eqchernoff})}{\leq}  
\exp(-\frac{\mathbb E(|V\cap W|)}{8}) \\ \nonumber
&\overset{(\ref{dnrencode-eq0})}{=}\exp(-\frac{2^{-(1-\varepsilon )n}|W|}{8})\\ \nonumber
\text{since }|W|\geq 2^{\varepsilon n}
\ \ \ \ &\leq \exp(-\frac{2^{(2\varepsilon-1) n}}{8})
 \end{align}
 On the other hand,
 \begin{align}\label{dnrencode-eq3}
 \log(|\mcal{\h V}|/|\mcal V|)
 &\overset{(\ref{dnrencode-eq1})}
 {>}\log(2^{-3qM})\\ \nonumber
 &= -3(\log 2) q 2^{n/2}\\ \nonumber
 \text{since }\varepsilon> 3/4\ \ \ \ \ 
 &\geq -\frac{2^{(2\varepsilon-1) n}}{8}
  \end{align}
  Thus, combine
  (\ref{dnrencode-eq2})
(\ref{dnrencode-eq3}),
we have $$
|\mcal{\h V}|/|\mcal V|>
\mathbb P\bigg(|W\setminus V|> (1-\frac{1}{2}\cdot 2^{-(1-\varepsilon)n})|W|\bigg).
$$
This justifies the conclusion of Claim \ref{dnrencode-claim0}.
\end{proof}

Now let $V_1\in\mcal{\h V}$ be promised by Claim \ref{dnrencode-claim0}
and update $W$ to be $2^n\setminus (V_0\cup V_1)$;
then, again, let $V_2\in\mcal{\h V}$ be promised by Claim \ref{dnrencode-claim0}
and update $W$ to be $2^n\setminus (V_0\cup V_1\cup V_2)$ etc.
Keep doing this until $|W|\leq 2^{\varepsilon n}$
and set $V_N:= W$.
Clearly we need to define at most 
$\frac{n}{\frac{1}{2}\cdot 2^{-(1-\varepsilon)n}}$
many $V_{\h N}$ (before $|W|\leq 2^{\varepsilon n}$) since by Claim \ref{dnrencode-claim0},
  deleting each $V_{\h N}$ from the set 
$W$ shrink the size of $W$ by a factor $<1-\frac{1}{2}\cdot 2^{-(1-\varepsilon)n}$.
That is,
upon defining $\frac{n}{\frac{1}{2}\cdot 2^{-(1-\varepsilon)n}}$
many
  $V_{\h N}$, we have
 $$|W|\leq  2^n\cdot (1-\frac{1}{2}\cdot 2^{-(1-\varepsilon)n})^{\frac{n}{\frac{1}{2}\cdot 2^{-(1-\varepsilon)n}}}
 \leq 2^n\cdot e^{-n}<1.$$

 For the trees $(T_{\h N}:= T_{V_{\h N}}:\h N\leq N)$, we  need not worry about 
 the first $N$ members of them (namely
 $(T_{\h N}:\h N<N)$)
 since their component has empty intersection with 
 the corresponding $F_\ell$.
 But the tree $T$ and $T_N$ may not.
 However, their width is at most $q$ while $|F_\ell|\geq 3q$.
i.e.,
For every $|\eta|\leq \ell\leq M$,
$$
\h F_\ell:= F_\ell\setminus \bigg(T(\ell)\cup T_N(\ell)\cup(\cup_{\h N<N}T_{\h N}(\ell))\bigg)\ne\emptyset.
$$
As commented at the beginning
of this proof, for every $\ell>M$, 
$$
\h F_\ell:= h(\ell)\setminus \bigg(T(\ell)\cup T_N(\ell)\cup(\cup_{\h N<N}T_{\h N}(\ell))\bigg)\ne\emptyset.
$$
Thus,
\begin{align}\nonumber
&[\eta]\cap\msf{DNR}^{T}_h\cap (\cap_{\h N\leq N} \msf{DNR}^{ T_{ \h N }}_h)
\text{ is non empty since it contains}\\ \nonumber
&\big(\prod_{\ell<|\eta|}
\{\eta(\ell)\}\big)\times
\prod_{\ell\geq |\eta|}\h F_\ell.
\end{align}
Thus $\{V_0,\cdots,V_N\}$ is a desired cover of $2^n$ and we are done.

\end{proof}

\end{proof}

\subsection{Non \encode\ for \ehd$_{>0}$}
\label{dnrencode-sectionnonencodepositive}

For non \encode\ of \ehd$_{>0}$, 
we have

\begin{theorem}
\label{enrencode-propnonencodepositiveehd}
Let $\epsilon>0$;
let computable non decreasing function $h\in\omega$
so that $h(n)\geq n^{1+\epsilon}$.
Then 
for every $x\in\omega^\omega$, there exists
a $\msf{DNR}_h$-solution $G$ to $x$ such that 
$G$ dose not compute any real of positive effective hausdorrf dimension. 
i.e., $\msf{DNR}_{n^{1+\epsilon}}$ does not \encode\ \ehd$_{>0}$.
\end{theorem}
\begin{proof}[Proof of \Cref{enrencode-propnonencodepositiveehd} assuming
combinatorial \Cref{dnrencode-lemcomb2}]
The proof is almost the same as \Cref{dnrencode-prop1} but
only differs at the combinatorial lemma \ref{dnrencode-lemcomb}.
We use the same condition
$(\eta,T)$ as \Cref{dnrencode-prop1}.
The requirements are, for each Turing functional $\Psi$,
each rational $\varepsilon >0$
and each $\t n\in\omega$,
\begin{align}\nonumber
\mcal R_{\Psi,\varepsilon,\t n}: &\text{ either }\Psi^G\text{ is non total}\\ \nonumber
&\text{ or }K(\Psi^G\uhr n)<\varepsilon n+2\log_2 n\text{\ \  for some }n\geq \t n.
\end{align}

Again, it suffices to prove the extension lemma.
\begin{lemma}[Extension]
\label{dnrencode-lemext2}
Given any nonempty condition $(\eta, T)$,
any rational $\varepsilon>0$ and $\t n\in\omega$,
there is a nonempty extension satisfying 
requirement $\mcal R_{\Psi,\varepsilon, \t n}$.
\end{lemma}
\begin{proof}
Recall from \Cref{dnrencode-lemext}
the 
 collection $\mcal L_n$
  of $V\subseteq 2^n$ such that 
  \begin{align}\nonumber
  &\text{for every candidate tree $\h T$,
  there exists }\\ \nonumber
  &\text{a  $\sigma\in (\eta,\h T)$
  such that $\sigma\in \Psi^{-1}(V)$.}
  \end{align}
  
  \noindent\textbf{Case 1.}
  For infinitely many $n$, 
  there exists $V_n\in\mcal L_n$ 
  such that $|V_n|\leq 2^{\varepsilon n}$.

The same as Case 1 of \Cref{dnrencode-lemext}.

 \noindent\textbf{Case 2.}
  For all but finitely many $n$, 
  there is no $V_n\in\mcal L_n$ 
  such that $|V_n|\leq 2^{\varepsilon n}$.

  This case  is also almost the same as Case 2 of \Cref{dnrencode-lemext}.
  The only difference is that now we use 
  combinatorial \Cref{dnrencode-lemcomb2}
  (instead of \Cref{dnrencode-lemcomb}).
  That is,   by  \Cref{dnrencode-lemcomb2}
  \footnote{Where we also assume $|\eta|$
  is sufficiently large depending on $h,q$
  and to be specified in the proof of Combinatorial \Cref{dnrencode-lemcomb2}.}, we
   obtain  some $n\geq \t n$ and 
cover $\mcal C$ of $2^n$
with $|V|\leq 2^{\varepsilon n}$ and $V\notin \mcal L_n$ for each $V\in\mcal C$,
some candidate trees $(T_V:V\in\mcal C)$ each
 witnesses $V \notin \mcal L_n$  respectively,
such that
 $$
 [\eta]\cap \msf{DNR}^{T}_h\cap (\cap_{V\in\mcal C}\msf{DNR}^{T_V}_h)\ne\emptyset.
 $$
  
  Again, let $\h T$ be the
pruned homogeneous tree generated by $(T_V:V\in\mcal C)$ and $T$,
i.e., $$ \h T(\ell) = T(\ell)\cup\ (\cup_{V\in\mcal C} T_V(\ell)) ,$$ 
we have 
$(\eta,\h T)$ is a nonempty extension of $(\eta,T)$
satisfying the requirement $\mcal R_{\Psi,\varepsilon,\t n}$.

\end{proof}
As commented before, the extension lemma justifies the conclusion 
of \Cref{enrencode-propnonencodepositiveehd}.
\end{proof}

It remain to  prove the combinatorial  \Cref{dnrencode-lemcomb2} used in 
Case 2 of \Cref{dnrencode-lemext2}.

\noindent\textbf{Combinatorial Lemma for \Cref{dnrencode-lemext2}.}


\begin{lemma}[Combinatorial Lemma]
\label{dnrencode-lemcomb2}

Suppose $|\eta|$ is sufficiently large depending on $h,q$.
Let $n\in\omega$ be sufficiently large
(depending on $h,q,\varepsilon$).
For each $V\subseteq 2^n$ with $|V|\leq 2^{\varepsilon n}$,
let $T_V$ be a pruned homogeneous tree rooted at the root of $T$
that is $q$-thin.
Then there exists a cover $\mcal C\subseteq \mcal P(2^n)$
of $2^n$ with $|V|\leq 2^{\varepsilon n}$ for 
each $V\in\mcal C$
such that 
$$
[\eta]\cap\msf{DNR}^{T}_h\cap (\cap_{V\in \mcal C} \msf{DNR}^{ T_{V}}_h)\ne\emptyset.
$$

\end{lemma}

We will construct $\mcal C$ together with a 
$$X\in 
[\eta]\cap\msf{DNR}^{T}_h\cap (\cap_{V\in \mcal C} \msf{DNR}^{ T_{V}}_h).
$$
Above level $|\eta|$, let $M:= 2^{\varepsilon n}/n$,
we divide $X$ into two sections:
$$X\uhr \big[|\eta|, M \big) \text{ and }\ \  X\uhr [M,\infty) . $$
For convenience, for each $V\subseteq 2^n$ with $|V|\leq 2^{\varepsilon n}$,
let $\h T_V$ be the join of   $T$ and $T_V$ .
i.e.,
\begin{align}\label{dnrencode-eqdefTV}
\text{$\h T_V(\ell) = T(\ell)\cup T_V(\ell)$ for all $\ell\in\omega$.
}
\end{align}

For the first section, we use the following lemma
\begin{lemma}
\label{dnrencode-lemsection1}
Let $k\in\omega$
and sufficiently large $n\in\omega$ (depending on $h,q,k,\varepsilon$).
Let collection of pruned homogeneous trees 
$(\t T_V: V\subseteq 2^n, |V|\leq 2^{\varepsilon n})$ 
each of width $\leq 2q$.
There exists a $\tau^*\in h^{[|\eta|,M)}$
such that for every set $U\subseteq 2^n$ with $|U| \leq k$,
there exists a set $V_U\subseteq 2^n$ with $  V_U\supseteq U$ and
$|V_U| \leq 2^{\varepsilon n}$
such that let $S_U:= \t T_{V_U}$, we have
\footnote{Recall that $\msf{DNR}^\sigma_h$
is the set of partial string $\tau\in \omega^{\subseteq\omega}$
(with no restriction on its domain)
such that    $\tau(\ell)\ne\sigma(\ell)$
for all $\ell\in dom(\tau)\cap dom(\sigma)$.}
$$\tau^*\in   \msf{DNR}^{S_U}_h.$$
\end{lemma}
\begin{proof}
The desired $\tau$ will be 
located in the following ``large" set $B$:
\begin{claim}
\label{dnrencode-claim1}
There exists a set $B\subseteq h^{[|\eta|,M)}$
with $|B|\leq3q M$
such that for every 
pruned homogeneous tree $\t T$
of width $ 2q$,
there exists a  $\tau\in B$ such that 
$\tau\in \msf{DNR}^{\t T}_h$.

\end{claim}
\begin{proof}

For each $m<3qM$,
let $\tau_m\in h^{[|\eta| ,M)}$
be such that $$\tau_m(\ell)\equiv m (\mod h(\ell)) 
\text{ for all }\ell\in \big[|\eta| , M\big).$$
Let $B:= \{\tau_m: m<3qM\}$.
Clearly 
$|B|\leq 3qM$.
On the other hand,
for every pruned homogeneous tree $\t T$
 of width $\leq 2q$, every $\ell\in [|\eta|,M)$,
 $\t T(\ell)$ eliminates $\leq 6q^2M/h(\ell)+2q$
 many $m<3qM$
 (in the sense that for these $m$, $\tau_m(\ell)\in \t T(\ell)$).
 Thus, 
 the total number of eliminated index $m<3qM$
 is bounded by $$6q^2M\cdot 2|\eta|^{-\epsilon}/\epsilon+2qM<3qM.$$
The last inequality is due to $|\eta|$ is sufficiently large depending on $h,q$.
So there is a $m<3qM$ that is not eliminated. i.e., 
$\tau_m(\ell)\notin \t T(\ell)$ for all $\ell\in [|\eta|,M)$.
i.e., $\tau_m\in \msf{DNR}^{\t T}_h$. 
\end{proof}

Suppose otherwise of \Cref{dnrencode-lemsection1}.
In particular,
for every $\tau\in B$,
\begin{align}\label{dnrencode-eq4}
&\text{there exists a $U_\tau\subseteq 2^n$
with $|U_\tau|\leq k$
such that }\\ \nonumber
&\text{ $\tau\notin   \msf{DNR}^{\t T_V}_h$
for all $2^n\supseteq V\supseteq U_\tau$
with $|V| \leq 2^{\varepsilon n}$.}
\end{align}

\noindent However, consider the union of $(U_\tau:\tau\in B)$
 denoted as $  V$,
 we have
 (by Claim \ref{dnrencode-claim1})
  $$|  V|\leq k|B| \leq k 3q 2^{\varepsilon n }/n <2^{\varepsilon n}.$$
The last inequality follows by sufficiently large of $n$
(depending on $h,q,k,\varepsilon$).
By our choice of $B$
(see Claim \ref{dnrencode-claim1}),
there is a $\tau^*\in B$ such that 
$$\tau^*\in \msf{DNR}^{\t T_V}_h.$$
On the other hand, $U_{\tau^*}\subseteq V$
so by (\ref{dnrencode-eq4})
$$\tau^*\notin \msf{DNR}^{\t T_V}_h.$$
Thus, a contradiction.
\end{proof}

For the second section,
we use the following lemma.
\begin{lemma}\label{dnrencode-lemsection2}
Let sufficiently large $k\in\omega$
(depending on $h,q,\varepsilon$)
and sufficiently large $n\in\omega$ (depending on $h,q,\varepsilon,k$),
we have
the following.
For every collection of pruned homogeneous trees
$(S_U: U\subseteq 2^n, |U|\leq k)$
each of width $\leq 2q$,
there exists a $\sigma^*\in h^{[M,\infty)}$
such that for every $\rho\in 2^n$,
there is a $2^n\supseteq U_\rho\ni \rho$ with $|U_\rho|\leq k$
such that $$\sigma^*\in \msf{DNR}^{S_{U_\rho}}_h.$$

\end{lemma}
\begin{proof}[Proof of \Cref{dnrencode-lemsection2} assuming
combinatorial \Cref{dnrencode-lemcombbs} and \Cref{dnrencode-lemcombnbs}]
It is natural to pay attention
to those partial strings that do not 
witness the conclusion for $\sigma^*$ of this lemma.
That is,
for each $\rho\in 2^n$,
consider the set $B_\rho$
of \emph{bad}
partial string $\sigma\in h^{[M,\infty)}$ (for $\rho$)
such that 
\begin{align}\nonumber
\text{there is no set $2^n\supseteq U\ni \rho$ with $|U|\leq k$
so that $\sigma\in \msf{DNR}^{S_U}_h$.}
\end{align}
Let $B:= \cup_{\rho\in 2^n}B_\rho$.
Let $\mu_h$ be the uniform measure on $h^{[M,\infty)}$,
in order to show $h^{[M,\infty)}\setminus B\ne\emptyset$,
we evaluate the $\mu_h$-measure of $B$.
To this end
we divide $B$ into two parts:
\begin{enumerate}
\item The first part $BS\subseteq B$ consists of $\sigma\in h^{[M,\infty)}$
so that there is a small set $I\subseteq [M,\infty)\cap\omega$
of coordinates, namely $|I| \leq 2/(\epsilon\varepsilon)$,
such that $\sigma\uhr I$ is already bad for some $\rho\in 2^n$.
That is,
\begin{align}\nonumber
\text{there is no set $2^n\supseteq U\ni \rho$ with $|U|\leq k$
so that $\sigma\uhr I\in \msf{DNR}^{S_U}_h$.}
\end{align}

\item The second part consists of the others.

\end{enumerate}

\noindent\emph{Measure of $BS$.}
We assume $k$ is sufficiently large depending on $h,q,\varepsilon$.
For the first part $BS$, note that 
for every $k$ members $\sigma_0,\cdots,\sigma_{k-1}$
of $BS$,
say $\sigma_{\h k}$ is bad for $\rho_{\h k}\in 2^n$,
let $U:= \{\rho_0,\cdots,\rho_{k-1}\}$,
we have 
$$
\sigma_{\h k}\notin \msf{DNR}^{S_U}_h\text{ for all }\h k<k.
$$

By  \Cref{dnrencode-lemcombbs} 
\footnote{\label{dnrencode-footnote0} Although $BS$ consists 
of partial strings with infinite domain,
for each $\sigma\in BS$, let 
set of coordinates $I\subseteq [M,\infty)\cap \omega$
with $|I|\leq 2/(\epsilon\varepsilon)$
so that $\sigma\uhr I $ is bad for some $\rho\in 2^n$.
Consider the set $\widehat{BS}$ of such $\sigma\uhr I$.
Clearly,  for every  $k$ members $\h\sigma_0,\cdots,\h\sigma_{k-1}$
of $\widehat{BS}$,
there exists set $U\subseteq 2^n$ with $|U|\leq k$
such that  $\h\sigma_0,\cdots,\h\sigma_{k-1} \notin \msf{DNR}^{S_U}_h$.
So \Cref{dnrencode-lemcombbs} applies to $\widehat{BS}$.
But $[BS]\subseteq [\widehat{BS}]$ so the measure bound also applies to $BS$.
 } (and sufficiently large of $k$),
we have $$\mu_h(BS)\leq o_{2/(\epsilon\varepsilon),q,k,n\rightarrow\infty}(1)= o_{\epsilon,\varepsilon,q,k,n\rightarrow\infty}(1).$$

\noindent\emph{Measure of $B\setminus BS$.}
The measure of this part
simply follows from \Cref{dnrencode-lemcombnbs}
(similarly as footnote \ref{dnrencode-footnote0}):
$$\mu_h(B_\rho\setminus BS)\leq O_q(M^{-\frac{2}{\epsilon\varepsilon}\epsilon})
=O_q(M^{-2/\varepsilon}).$$

\noindent\emph{Measure of $B$.}
Thus
\begin{align}
\mu_h(B)\leq &\sum_{\rho\in 2^n}\mu_h(B_\rho\setminus BS)+ \mu(BS)
\\ \nonumber
\leq& 2^n\cdot O_q(M^{- 2/\varepsilon} )+o_{\epsilon,\varepsilon,q,k,n\rightarrow\infty}(1)
\\ \nonumber
=&O_q(2^n\cdot 2^{-2n}\cdot n^{2/\varepsilon}) +o_{\epsilon,\varepsilon,q,k,n\rightarrow\infty}(1)<1.
\end{align}

\end{proof}

\begin{proof}[Proof of \Cref{dnrencode-lemcomb2}]
Let $k\in\omega$ be sufficiently large
depending on $h,q,\varepsilon$ 
and $n\in\omega$ be sufficiently large depending on $h,q,k$
so  \Cref{dnrencode-lemsection1} \Cref{dnrencode-lemsection2}
applies.
\begin{itemize}
\item Let, by \Cref{dnrencode-lemsection1}
(where pruned homogeneous tree $\t T_V$ is substituted by $\h T_V$
defined by (\ref{dnrencode-eqdefTV})),
collection  $(V_U\subseteq 2^n: U\subseteq 2^n, |U|\leq k)$
with $V_U\supseteq U$ and with $|V_U|\leq 2^{\varepsilon n}$,
and $\tau^*\in h^{[|\eta|,M)}$
such that let $S_U:= \h T_{V_U}$,
\begin{align}
\label{dnrencode-eq10}
\tau^*\in \msf{DNR}^{S_U}_h
 \text{ for all }U\subseteq 2^n\text{ with }|U|\leq k. 
\end{align}
\item Then let, by 
\Cref{dnrencode-lemsection2},
collection $(U_\rho\subseteq 2^n:\rho\in 2^n)$
with $|U_\rho|\leq k$ 
and $\sigma^*\in h^{[M,\infty)}$
such that 
\begin{align}
\label{dnrencode-eq11}
\sigma^*\in \msf{DNR}^{S_{U_\rho}}_h
 \text{ for all }\rho\in 2^n.
 \end{align}

\end{itemize}
Clearly the collection $\mcal C$
of $V$ so that for some $\rho\in 2^n$,
$V=V_{U_\rho}$ is a cover of $2^n$
since $V_{U_\rho}\supseteq U_\rho\ni \rho$.
On the other hand,
(\ref{dnrencode-eq10})(\ref{dnrencode-eq11})
gives:
$$
\eta\tau^*\sigma^*\in [\eta]\cap \msf{DNR}^{\h T_V}_h
=[\eta]\cap \msf{DNR}^T_h\cap \msf{DNR}^{  T_V}_h\text{ for all }V\in\mcal C.
$$
Thus we are done.
\end{proof}

It remains to prove the two combinatorial lemmas
used in \Cref{dnrencode-lemsection2}.

\noindent\textbf{Combinatorial Lemmas for   \Cref{dnrencode-lemsection2}.}

For measure of $BS$.
\begin{lemma}\label{dnrencode-lemcombbs}
Let $\t q, j\in\omega$ and $k\in\omega$
be sufficiently large depending on $j,\t q$;
let $n\in\omega$ be sufficiently large depending on $h,\t q,k,j$
(and recall $M:= 2^{\varepsilon n}/n$);
we have the following.
Let set $\t B\subseteq h^{\subseteq [M,\infty)}$,
so that
\begin{enumerate}
\item For every $\sigma\in \t B$, $|dom(\sigma)|\leq j$;
\item For every  $\sigma_0,\cdots,\sigma_{k-1}\in \t B$
(not necessary distinct),
there is a pruned homogeneous tree $\t T $
of width $\leq \t q$ such that $\sigma_0,\cdots,\sigma_{k-1}\notin \msf{DNR}^{\t T}_h$.

\end{enumerate}
Then $\mu_h([\t B])=o_{j,\t q, k,n\rightarrow\infty}(1)$.
\end{lemma}
\begin{proof}

In  proof of \Cref{dnrencode-lemcombbs},
  the hypothesis item (2) of $\t B$
  is referred to as $(k,\t q)$-$\msf{DNR}_h$-\emph{small}.
We prove by induction on $j$.
For $j=0$, $\t B$ must be empty
so the conclusion is trivially true.

It is convenient to regard 
$\sigma\notin \msf{DNR}^{\t T}_h$
as: the image of $\sigma$ and $\t T$
has nonempty intersection.
Here the \emph{image} of $\t T$
refers to the set  $$\big\{(\ell, a): \ell\in\omega, a\in \t T(\ell)\big\}.$$

In proof of \Cref{dnrencode-lemcombbs},
for $J\subseteq [M,\infty)\cap \omega$ and $\t k\in\omega$,
 a \emph{$(\t k,J)$-sunflower} $s$
is a $\t k$-tuple  of (distinct)  partial strings
$\sigma_0,\cdots,\sigma_{\t k-1}\in h^J$ 
such that for some partial string 
$\tau$ (possibly $dom(\tau)=\emptyset$), 
we have $$image(\sigma_{\t k_0})\cap image(\sigma_{\t k_1}) = image(\tau)$$
for all $\t k_0\ne \t k_1<\t k$.
It is obvious but important to note that 
 \begin{align}\label{dnrencode-eq5}
 |dom(\tau)|\leq |J|-1.
 \end{align}

\ \\
\noindent\emph{Key observation.} 
Note that let $J\subseteq [M,\infty)\cap \omega$ with $|J|\leq j$
and $\t k>\t qj$,
 if for some $(\t k,J)$-sunflower
$s=\{\sigma_0,\cdots,\sigma_{\t k-1}\}$ (witnessed by $\tau$)
and some pruned homogeneous tree $\t T$ of width $\leq \t q$,
 $image(\t T)$ has nonempty intersection with 
that of   $\sigma_0,\cdots,\sigma_{\t k-1}$,
then it must be the case that 
\begin{align}\label{dnrencode-eq6}
image(\t T)\cap image(\tau)\ne\emptyset.
\end{align}
This is because,
$image(\sigma_{\h k})\setminus image(\tau)$ are mutually disjoint
(and nonempty), while the cardinality of $J$-image of $\t T$
(which is $image(\t T )\cap J\times\omega$
denoted as $image(\t T\uhr J)$)
is $\leq \t q j<\t k$. So 
\begin{align}\nonumber
&\text{it is impossible 
that for every }\h k<\t k\\ \nonumber
&image(\t T)\cap (image(\sigma_{\h k})\setminus image(\tau))\ne\emptyset.
\end{align}

\ \\

\noindent\emph{Measure of the sunflower part of $\t B$.}
Now for each $J\subseteq [M,\infty)\cap\omega $
with $1\leq |J|\leq j$,
take a \emph{ maximal} collection $\mcal S_J$
of mutually disjoint $(2\t qj,J)$-sunflowers in $\t B\cap h^J$,
where maximal means 
\begin{align}\label{dnrencode-eq7}
\text{there is no $(2\t q j,J)$-sunflower }
\h s\subseteq (\t B\cap h^J)\setminus (\cup_{s\in \mcal S_J} s).
\end{align}
Let $\mcal S$ be the union of $\mcal S_J$
and for each $s\in\mcal S_J$ let $\tau_s$ be a witness for 
sunflower of $s$.
By key observation (\ref{dnrencode-eq6}),
\begin{align}
\text{ the set }
\{\tau_s: s\in\mcal S\}
\text{ is }(k/(2\t q j), \t q)-\msf{DNR}_h\text{-small}.
\end{align}
By (\ref{dnrencode-eq5})  $|dom(\tau_s)|\leq j-1$ for all $s\in\mcal S$,
which enables to apply induction hypothesis, which gives
\begin{align}\label{dnrencode-eq8}
\mu_h(\cup_{s\in\mcal S}[\tau_s])=o_{j-1,\t q, k/(2\t q j),n\rightarrow\infty}(1)
=o_{j,\t q, k,n\rightarrow\infty}(1).
\end{align}

\ \\

\noindent\emph{Measure of the rest of $\t B$.}
We now use Erdős–Rado sunflower lemma:
\begin{lemma}
[Erdős–Rado Sunflower Lemma,\cite{ErdosRado1960}]
\label{dnrencode-lemsunflower}
For any $k_0\in\omega$,
any collection $A$ 
of $k_0$-element sets (of anything),
if $|A|>k_0!(k_1-1)^{k_0}$,
then  $A$ admits a sunflower
of size $k_1$,
which is a $k_1$-element set $s \subseteq A$
such that 
for some set $a$, $a_0\cap a_1 = a$ for all distinct $a_0,a_1\in s$.

\end{lemma}
Therefore, by maximal of $\mcal S_J$, apply sunflower lemma,
we have
$$
|(\t B\cap h^J)\setminus (\cup_{s\in\mcal S_J}[\tau_s]^\preceq)|\leq O_{j,k}(1)
$$
 where the $O_{j,k}(1)$ does not depend on $J$.
 Thus,
 \begin{align}\label{dnrencode-eq9}
 \mu_h\bigg([\t B]\setminus (\cup_{s\in\mcal S}[\tau_s])\bigg)
  &\leq \sum_{J\subseteq [M,\infty)\cap \omega,1\leq |J|\leq j}
  \mu_h\bigg((\t B\cap h^J)\setminus (\cup_{s\in\mcal S_J}[\tau_s]^\preceq)\bigg)\\ \nonumber
  &\leq \sum_{J\subseteq [M,\infty)\cap \omega,1\leq |J|\leq j} O_{j,k}(1)\cdot \prod_{\ell\in J}\frac{1}{h(\ell)}\\ \nonumber
  &\leq O_{j,k}(1)\cdot \sum_{1\leq \h j\leq j}\bigg(\sum_{\ell\geq M}\frac{1}{h(\ell)}\bigg)^{\h j} = o_{j,k,n\rightarrow\infty}(1).
 \end{align}

Combine (\ref{dnrencode-eq8})(\ref{dnrencode-eq9})
the conclusion follows.

\end{proof}

For measure of $B\setminus BS$.

\begin{lemma}
\label{dnrencode-lemcombnbs}

Let $\t q, j\in\omega$ and $n\in\omega$
be sufficiently large (depending on $h,\t q,j,\varepsilon$).
Let collection $\mcal S$
of pruned homogeneous trees of width $\leq \t q$.
Let set $\t B\subseteq h^{\subseteq [M,\infty)}$,
so that for every $\sigma\in \t B$,
\begin{enumerate}
\item   $\infty>|dom(\sigma)|\geq j$;
\item For every  $S\in\mcal S$,
  $\sigma \notin \msf{DNR}^S_h$ (call this $\sigma$ is \emph{bad} for $\mcal S$).
Moreover, $\sigma$ is  \emph{minimal} for being bad for $\mcal S$ in the sense:
  there is no $J\subsetneq dom(\sigma)$
  such that $\sigma\uhr J $
is bad for $\mcal S$.
\end{enumerate}
Then $\mu_h([\t B])=O_{\t q}(M^{-\epsilon j})$.

\end{lemma}
 
\begin{proof}
Fix a  finite set of coordinates $J\subseteq [M,\infty)\cap\omega$,
we show
that 
\begin{align}\label{dnrencode-eq12}
|\t B\cap h^J|\leq  \t q^{|J|}|J|!.
\end{align}
Pick a $S_0\in\mcal S$, to make $\sigma\notin \msf{DNR}^{S_0}_h$,
$image(\sigma)$ must include 
one element of $image(S_0 \uhr J)$,
while there are $\leq \t q|J|$ many elements in $image(S_0 \uhr J)$,
so  there are $\leq \t q|J|$ many possibilities on how 
$image(\sigma)\cap image(S_0 \uhr J)$ is satisfied.
Regard  each possibilities
as a partial strings $\sigma_0,\cdots,\sigma_{\t q|J|-1}$
(with their image a singleton set).
Next, for each of these partial strings, say $\sigma_{j_0}$,
pick a $S_1\in\mcal S$ so that $$image(\sigma_{j_0})\cap image(S_1\uhr J)=\emptyset.$$
If no such $S_1$ exists throw away $\sigma_{j_0}$
since it is already bad for  $\mcal S$
while we are only counting bad partial strings 
that are minimal with domain $J$.
Note that $image(S_1\uhr J\setminus dom(\sigma_{j_0}))$
contains $\leq \t q(|J|-1)$
many elements. So there 
are $\leq \t q(|J|-1)$
many possibilities on how $image(\sigma)\cap image(S_1 \uhr J)$ is satisfied
when $\sigma$ extends $\sigma_{j_0}$.
Keep doing this until obtaining a partial string $\sigma$ with $dom(\sigma) = J$.

Clearly $|\t B\cap h^J|$ is bounded by the number of partial strings
$\sigma$ obtained as above
(that are not throw away during the above procedure).
This verifies
(\ref{dnrencode-eq12}).

Thus,
\begin{align}
\mu_h([\t B])&  \leq \sum_{\t j\geq j}\ \ \sum_{J\subseteq [M,\infty)\cap \omega, |J| = \t j}
|\t B\cap h^J|\cdot\prod_{\ell\in J}\frac{1}{h(\ell)}\\ \nonumber
&\leq \sum_{\t j\geq j}\ \ \sum_{J\subseteq [M,\infty)\cap \omega, |J| = \t j}\t q^{\t j}|\t j|!\cdot\prod_{\ell\in J}\frac{1}{h(\ell)}\\ \nonumber
&\leq \sum_{\t j\geq j} \t q^{\t j} \bigg(\sum_{\ell\geq M}\frac{1}{h(\ell)}\bigg)^{\t j}\\ \nonumber
&\leq O(\t q^j M^{-\epsilon j}).
\end{align}
The last inequality follows by sufficiently large of $n$
(depending on $h,\t q,j,\varepsilon$)

\end{proof}

 

\section*{Acknowledgement}
We  thank Liang Yu for introducing to us the question of effective hausdorrf dimension
of minimal degree.

\noindent\textbf{Funding.} Lu Liu is supported by  National Natural Science Foundation of China grant 12471002.

\noindent\textbf{Use of AI.}  
We use   Chatgpt 6.2-astra to explore proofs,  checking proofs, literature search
 and polishing. 
Author read and checked all results and proofs provided by AI and take full responsibility.

\end{document}